%% file: main.tex
\documentclass[artical]{amsart}

\usepackage{amscd,amsthm,amsfonts,amssymb,amsmath,esint}
\usepackage{mathrsfs}
\usepackage[colorlinks=true]{hyperref}
\usepackage{fullpage}
\usepackage[all]{xy}
\usepackage{CJK}
\usepackage{graphicx}
\usepackage{multicol}
\usepackage{tikz}
\usepackage{xcolor}
\usepackage{bbm}
\usepackage{enumerate}
\usepackage{diagbox}
\usepackage{bbding}

\newcommand{\BA}{{\mathbb {A}}} 
 
 \newcommand{\BF}{{\mathbb {F}}}

\newcommand{\BQ}{{\mathbb {Q}}}

 \newcommand{\BZ}{{\mathbb {Z}}}

\newcommand{\CA}{{\mathcal {A}}} 
 
\newcommand{\CE}{{\mathcal {E}}} \newcommand{\CF}{{\mathcal {F}}}
\newcommand{\CG}{{\mathcal {G}}} \newcommand{\CH}{{\mathcal {H}}}
 
\newcommand{\CK}{{\mathcal {K}}} \newcommand{\CL}{{\mathcal {L}}}
\newcommand{\CM}{{\mathcal {M}}} \newcommand{\CN}{{\mathcal {N}}}
\newcommand{\CO}{{\mathcal {O}}} \newcommand{\CP}{{\mathcal {P}}}
 
\newcommand{\CS}{{\mathcal {S}}} \newcommand{\CT}{{\mathcal {T}}}
\newcommand{\CU}{{\mathcal {U}}} 
\newcommand{\CW}{{\mathcal {W}}}

\newcommand{\fm}{{\mathfrak{m}}}

 \newcommand{\sJ}{\mathscr{J}}
\newcommand{\sK}{\mathscr{K}} 
  \newcommand{\sN}{\mathscr{N}}
    \newcommand{\sP}{\mathscr{P}}
   
  \newcommand{\sT}{\mathscr{T}}

 \newcommand{\bA}{{\mathbf {A}}}

 \newcommand{\bH}{{\mathbf {H}}}

\newcommand{\ab}{{\mathrm{ab}}}                     %abelian
\newcommand{\Alb}{{\mathrm{Alb}}}
\newcommand{\Br}{{\mathrm{Br}}}                     %Brauer group
\newcommand{\cok}{{\mathrm{cok}}}               %Coker
\newcommand{\cts}{{\mathrm{cts}}}                 %continuous
\newcommand{\drv}{{\mathrm{d}}}                
\newcommand{\dlog}{{\mathrm{dlog}}}                 %different logarithm
\newcommand{\Div}{{\mathrm{Div}}}                   %Divisible
\newcommand{\et}{\text{\'{e}t}}                     %etale cohomology
\newcommand{\ev}{{\mathrm{ev}}}                                %evaluation
\newcommand{\Ext}{\mathrm{Ext}}                     %Extension
\newcommand{\fppf}{{\mathrm{fppf}}}                 %fppf morphism
\newcommand{\Frob}{{\mathrm{Frob}}}                 %Frobenius

\newcommand{\Gal}{{\mathrm{Gal}}}                   %Galois group
\newcommand{\Hom}{{\mathrm{Hom}}}                   %homomorphism
\newcommand{\CHom}{{\CH\mathrm{om}}}                %homomorphism sheaf
\newcommand{\BHom}{{\bH\mathrm{om}}}                %homomorphism sheaf
\newcommand{\im}{{\mathrm{im}}}                     %image
\newcommand{\Lie}{{\mathrm{Lie}}}                   %Lie group
\newcommand{\Norm}{{\mathrm{Norm}}}                 %Norm
\newcommand{\ord}{{\mathrm{ord}}}                   %order
\newcommand{\Pic}{\mathrm{Pic}}                     %Picard
\newcommand{\BPic}{\mathbf{Pic}}                    %Picard scheme
\newcommand{\Prin}{\mathrm{Prin}}                   %principal
\newcommand{\Sch}{{\mathrm{Sch}}}                   %category of schemes
\newcommand{\Sel}{{\mathrm{Sel}}}                   %Selmer
       
\newcommand{\se}{{\mathrm{s}}}                      %seperable
\newcommand{\sm}{{\mathrm{sm}}}
\newcommand{\Spec}{{\mathrm{Spec}\,}}               %spectrum
\newcommand{\Res}{{\mathrm{Res}}}                   %residue
\newcommand{\Ga}{\mathbb{G}_a}                      %additive group
\newcommand{\Gm}{\mathbb{G}_m}                      %multiplicative group
\font\cyr=wncyr10 \newcommand{\Sha}{\hbox{\cyr X}}
 
\newcommand{\plim}{\varprojlim\limits}

\newcommand{\lra}{\longrightarrow}                      %long right arrow

\newcommand{\surj}{\twoheadrightarrow}                  %surjective
\newtheorem{thm}{Theorem}[section]

\newtheorem{theorem}[thm]{Theorem}

\newtheorem{corollary}[thm]{Corollary}

\newtheorem{lemma}[thm]{Lemma}

\newtheorem{proposition}[thm]{Proposition}

\theoremstyle{definition}

\newtheorem{definition}[thm]{Definition}

\theoremstyle{remark}

\newtheorem{remark}[thm]{Remark}

\numberwithin{equation}{subsection}

\def\mat(#1,#2,#3,#4){\begin{pmatrix}#1 & #2 \\ #3 & #4\end{pmatrix}}

\title{On Tate--Shafarevich groups of one-dimensional families of semi-abelian varieties over global function fields}
\author{Ziyang Zhang}
\address{Dipartimento di Matematica, Universit{\`a} di Pisa, Largo Bruno Pontecorvo 5, 56127 Pisa, Italy}
\email{ziyang.zhang@phd.unipi.it}
\date{\today}

\begin{document}

\begin{abstract}
    Let $C$ be a smooth geometrically integral curve over a global function field $k$ of characteristic $p>0$, and let $K=k(C)$.
    We study Tate--Shafarevich groups defined by local triviality at the completions of $K$ associated with closed points of $C$.
    Under suitable hypotheses, we prove their finiteness for constant semi-abelian varieties, extending results of Harari and Szamuely over number fields to global function fields.
    In the abelian case, our results include the $p$-primary torsion and extend the prime-to-$p$ finiteness theorem of Sa\"{\i}di and Tamagawa.
    Finally, we exhibit a constant smooth connected wound unipotent group with an infinite Tate--Shafarevich group over a supersingular elliptic curve.
\end{abstract}

\maketitle
%\tableofcontents
%\newpage

\input{sect_introduction}
\input{sect_notation}

\input{sect_constant}
\input{sect_linear}

\input{sect_obstruction}

\input{sect_semi_abelian}
\input{sect_counterexample}

\bibliographystyle{alpha}
\bibliography{reference}

\end{document}

%% file: sect_introduction.tex
\section{Introduction}\label{Introduction}
    
    Let $C$ be a smooth, separated and geometrically integral curve over a field $k$ of characteristic $p\geq0$, and let $K=k(C)$ be its function field.
    Write $C^{(1)}$ for the set of codimension $1$ points of $C$, $\hat \CO_c$ for the completion of the local ring of $C$ at $c\in C^{(1)}$, and $\hat K_c$ for the fraction field of $\hat \CO_c$.
    Denote by $d_C$ the positive generator of the ideal $([k(c):k])_{c\in C^{(1)}}\subseteq\BZ$.
    
    \begin{definition}\label{def_tate_sha_gp}
        Let $G$ and $\CG$ be commutative group schemes over $K$ and $C$, respectively.
        We define the Tate--Shafarevich groups relative to $C$ and their integral versions by \begin{equation*}
            \begin{aligned}
                \Sha^i_C(G)&:=\ker(\theta^i_{C,G}:H^i(K,G)\lra\prod_{c\in C^{(1)}}H^i(\hat K_c,G)),\\
                \CK^i_C(\CG)&:=\ker(\vartheta^i_{C,\CG}:H^i(C,\CG)\lra\prod_{c\in C^{(1)}}H^i(\hat\CO_c,\CG))
            \end{aligned}
        \end{equation*} for each $i\geq0$.
    \end{definition}
    
    Throughout this paper, cohomology refers to flat cohomology.
    In characteristic zero, Harari and Szamuely proved that $\Sha^1_C(G)$ is finite for every constant commutative algebraic group $G$ when $k$ is a number field or when $k$ is finitely generated over $\BQ$ and $C$ has a $k$-rational point \cite[Thm. 1.1]{HS22}.
    It is natural to ask whether the same finiteness holds in characteristic $p>0$.
    We study the analogue question when $k$ is a global function field and analyse the additional difficulties arising in positive characteristic.
    
    \vspace{0.5em}
    In characteristic zero, algebraic groups are smooth, and commutative unipotent groups are vector groups, whose degree-one cohomology vanishes over every field extension.
    Over an imperfect field of positive characteristic, unipotent groups need not be split, and the quotient of a smooth connected affine group by its unipotent radical may be pseudo-reductive rather than a torus.
    The affine kernel in the Chevalley decomposition need not be smooth, even when the group itself is smooth.
    These structural differences introduce additional difficulties in positive characteristic.

    These differences also affect the relation between integral and generic cohomology.
    As shown in Section \ref{sect_constant_groups}, restriction to the generic point induces a surjection $\CK^1_C(\CG)\to\Sha^1_C(G)$, which is an isomorphism when $G_k$ is proper.
    Since $\Sha^1_C(G)$ is torsion, the finite generation of $\CK^1_C(\CG)$ implies the finiteness of $\Sha^1_C(G)$.
    For unipotent groups in positive characteristic, however, this finite generation can fail even in the simplest case.
    If $C$ is proper of positive genus, $\CK^1_C(\Ga)=H^1(C,\CO_C)$ is not finitely generated, whereas $\Sha^1_C(\Ga)=0$.

    We focus instead on constant semi-abelian varieties, for which the torus and abelian parts lead to finiteness results under suitable hypotheses.
    In the abelian case, the main new difficulty is the contribution of $p$-primary torsion, which requires methods beyond the \'etale description of prime-to-$p$ torsion.
    Our results account for this contribution and, together with the finite and multiplicative cases, yield the following finiteness theorem.
    
    \begin{theorem}[Theorems \ref{thm_finite_fini_sha}, \ref{thm_mult_fini_sha}, and \ref{thm_semi_ab_fini_sha}]\label{thm_main_ab}
        Let $G$ be a commutative algebraic group over $K$.
        If $G$ is finite, then $\Sha^1_C(G)=0$.
        Suppose further that $G=G_k\times_k K$ for a commutative algebraic group $G_k$ over $k$.
        Assume one of the following \begin{enumerate}[(i)]
            \item $G_k$ is of multiplicative type;
            \item $G_k$ is a semi-abelian variety, $C$ is proper, and $p\nmid d_C$;
        \end{enumerate}
        Then $\Sha^1_C(G)$ is finite.
    \end{theorem}

    In the abelian case, we generalise the finiteness theorem of Sa\"{\i}di and Tamagawa \cite[Thm. 4.1]{ST20} to the full Tate--Shafarevich group and give a different proof in the cases covered by both results.
    The condition that $C$ is proper allows us to use its Jacobian to describe the geometric cohomology of the abelian quotient and to control the integral obstruction for the extension by the torus.
    The condition $p\nmid d_C$ allows us to control the contribution of constant torsors using the prime-to-$p$ finiteness results for classical Tate--Shafarevich groups.

    We first study the vanishing of the Tate modules.
    Through Selmer groups, we can relate the Tate modules of $\Sha^1_C(A)$ to geometric cohomology, where the main issue is to find a description that also includes the prime $p$.
    For this purpose, we use Raynaud's interpretation of the cohomology of finite flat group schemes through the Picard functor \cite[Prop. 6.2.1]{Ray70}.
    With Cartier duality, this allows us to describe the geometric contribution at each torsion level by homomorphisms between the torsion group schemes of the Jacobian of $C$ and $A_k$.
    In contrast to the description through the \'etale fundamental group, we can use this interpretation for the $p$-adic Tate module as well, bringing every prime within the scope of the comparison.
    We use the Tate theorems on homomorphisms of abelian varieties in this setting to establish $T_\ell\Sha^1_C(A)=0$ for every prime $\ell$.

    At finite level, the main difficulty is the contribution of $p$-primary torsion.
    In characteristic zero, and at prime-to-$p$ torsion levels in positive characteristic, the Selmer group $\Sel_n(A)$ relates the $n$-torsion subgroup of $\Sha^1_C(A)$ to $H^1(C,\CA[n])$.
    Since $\CA[n]$ is finite \'etale, its geometric cohomology $H^1(\bar C,\CA[n])$ can be computed using the \'etale fundamental group.
    When $p\mid n$, the Selmer construction remains available through flat cohomology, but the group scheme $\CA[n]$ has a non-trivial connected part that cannot be treated by \'etale methods.
    We treat its connected unipotent contribution by analysing $\alpha_p$-torsors.
    An injectivity result for the specialisation of these torsors, together with the cohomological reductions of Section \ref{sect_obstruction_exact}, allows us to control their contribution to the integral Tate--Shafarevich groups.
    This establishes finiteness at each torsion level.
    The vanishing of the Tate modules then gives finiteness of each primary component, and a finite coefficient version of the Tate conjecture shows that all but finitely many components vanish.

    \vspace{0.5em}
    At the end of the paper, we give a counterexample to finiteness by exhibiting an infinite Tate--Shafarevich group.
    In a subsequent manuscript, we will prove the infinitude of Tate--Shafarevich groups for a broader class of pairs of unipotent groups and curves.

    \begin{theorem}[Theorem \ref{counterexample_thm_counterexample}]\label{thm_main_counterexample}
        Let $k=\BF_3(t)$, let $E/k$ be the supersingular elliptic curve given by $y^2=x^3-x$, and put $K=k(E)$.
        There exists a smooth connected commutative $3$-torsion $k$-wound unipotent group $U_k$ with $U=U_k\times_k K$ such that $\Sha^1_E(U)$ is infinite.
    \end{theorem}

    \vspace{0.5em}
    The paper is organised as follows.
    Section \ref{sect_notation_and_preliminaries} fixes notation and recalls preliminary results.
    Section \ref{sect_constant_groups} establishes the reductions to smooth groups and integral models and uses classical Tate--Shafarevich groups to control the contribution of constant torsors in the comparison with geometric cohomology.
    Section \ref{sect_obstruction_exact} introduces the obstructions associated with extensions and establishes the comparison lemmas used in subsequent reductions.
    Section \ref{sect_linear_groups} treats linear groups, proving vanishing for finite groups and finiteness for constant groups of multiplicative type.
    In Section \ref{sect_semi_abelian_varieties}, we first treat the abelian case and then combine it with the multiplicative case of Section \ref{sect_linear_groups} to prove finiteness for semi-abelian varieties.
    Section \ref{sect_unipotent_counterexample} gives a counterexample to finiteness for unipotent groups.
    
    \vspace{0.5em}
    \noindent\textbf{Acknowledgements.}
    I would like to thank my supervisor Tam{\'a}s Szamuely for many fruitful discussions on this topic and for his valuable comments and suggestions on the manuscript.
    I would also like to thank Yang Cao, Sheng Chen and Pietro Leonardini for their useful discussions.
    This work is supported by China Scholarship Council program No. 202406340029.

    \vspace{0.5em}
    \noindent\textbf{AI Declaration.}
    ChatGPT was used only to construct a unipotent group $U_k$ fitting into the exact sequence \eqref{counterexample_eq_extension} and becoming split over $k^{1/p}$.
    All other ideas and proofs in this article are pure human thought.

%% file: sect_notation.tex
\section{Notation and preliminaries}\label{sect_notation_and_preliminaries}

    Let $X$ be a smooth, projective, geometrically integral curve over a finite field $\BF_q$ of characteristic $p$.
    Let $k:=\BF_q(X)$ be the function field of $X$.
    Denote by $\Omega_k$ the set of places of $k$.
    Let $C$ be a smooth, geometrically integral curve over $k$.
    Let $K:=k(C)$ be the function field of $C$.
    Unless stated otherwise, cohomology is fppf cohomology with respect to the big fppf site $(\Sch/S)_\fppf$ for any scheme $S$.

    For any place $v\in\Omega_k$, let $\CO_v$ (resp. $\hat \CO_v$) be the henselisation (resp. the completion) of the local ring $\CO_{X,v}$ of $X$ at $v$.
    Let $k_v$ (resp. $\hat k_v$) be the fraction field of $\CO_v$ (resp. $\hat \CO_v$).
    Let $C^{(1)}$ be the set of codimension $1$ points of $C$.
    The notation $c\in C^{(1)}$ ranges over all closed points of $C$.
    Denote by $d_C$ the positive generator of the ideal $([k(c):k])_{c\in C^{(1)}}\subseteq\BZ$.
    For any closed point $c\in C^{(1)}$, let $\CO_c$ (resp. $\hat \CO_c$) be the henselisation (resp. the completion) of the local ring $\CO_{C,c}$ of $C$ at $c$.
    Let $K_c$ (resp. $\hat K_c$) be the fraction field of $\CO_c$ (resp. $\hat \CO_c$).
    Let $k(c)$ be the residue field of $\CO_{C,c}$; it is also the residue field of $\CO_c$ and $\hat \CO_c$.
    By \cite[\S34]{Mat80}, the local ring $\CO_{C,c}$ of $C$ at $c$ is excellent, being the localisation of a ring of finite type over a field; hence $\CO_c$ is excellent as the henselisation of an excellent ring by \cite[Cor. 18.7.6]{EGAIV_IV}, and $\hat \CO_c$ is excellent as a complete Noetherian local ring by \cite[\S34]{Mat80}.

    Varieties in this paper are integral separated schemes of finite type over their base fields.
    Let $E$ be a field and let $Y$ be a scheme over $E$.
    For a field extension $E^\prime/E$, write $Y_{E^\prime}=Y\times_E E^\prime$.
    Let $\bar E/E$ be an algebraic closure and let $E^\se/E$ be a separable closure.
    Write $\bar Y=Y\times_E\bar E$ and $Y^\se=Y\times_E E^\se$.
    Denote by $\Gamma_E$ the absolute Galois group $\Gal(E^\se/E)$.

    Throughout this paper, group schemes are commutative and of finite type over their base schemes.
    For any group scheme $\CG$ over $C$, let $G:=\CG\times_C K$ be the generic fibre over $K$.
    We say that $\CG$ (resp. $G$) is constant if there exists a group scheme $G_k$ over $k$ such that $\CG\simeq G_k\times_k C$ (resp. $G\simeq G_k\times_k K$).
    We call $G_k$ the constant part of $\CG$ (resp. $G$).
    For any group scheme $G_k$ over $k$, there exist an open subset $U\subseteq X$ and an fppf group scheme $\CG_k$ over $U$ such that $G_k\simeq \CG_k\times_U k$; we call $\CG_k$ an integral model of $G_k$.

    For an fppf sheaf of abelian groups $\CE$ on a scheme $S$, denote by $\Gamma(S,\CE)$ its group of sections over $S$.
    For a ring $E$ and an $E$-point $i:\Spec(E)\to S$, write $H^r(E,\CE)$ for $H^r(\Spec(E),i^*\CE)$.
    Similarly, for an open subscheme $W\subseteq S$, we write $H^r(W,\CE)$ for $H^r(W,\CE_{|W})$.
    For a field extension $E^\prime/E$ and a subgroup $A\subseteq H^r(S_E,\CE)$, denote by $A^{E^\prime/E}$ the image of $A$ under the restriction map $H^r(S_E,\CE)\to H^r(S_{E^\prime},\CE)$.

    Let $E$ be a field and let $G_E$ be an algebraic group over $E$.
    Denote by $G_E^\sm$ its largest smooth closed subgroup.
    It is characterised by $G_E^\sm(E^\prime)=G_E(E^\prime)$ for every separable extension $E^\prime/E$, and its formation commutes with separable field extensions \cite[Lem. C.4.1]{CGP15}.
    By \cite[Thm. 2.3]{Bri17}, there is a linear subgroup $L_E\subseteq G_E$ such that $A_E:=G_E/L_E$ is an abelian variety.
    When $G_E$ is connected, there exists a smallest such group $L_E$, which is also connected.
    In this case, $A_E$ is called the abelian quotient of $G_E$.
    For a smooth connected group $G_E$, its affinisation $\Spec(\Gamma(G_E,\CO_{G_E}))$ is a smooth connected affine group.
    The kernel of the canonical homomorphism to its affinisation is smooth connected and anti-affine, meaning that every global regular function on $G_E$ is constant.
    If $E$ has positive characteristic, this kernel is a semi-abelian variety \cite[Thm. 3.1.5]{Con12a}.

    For an affine group $L_E$, denote by $M_E$ its largest subgroup of multiplicative type.
    The quotient $U_E:=L_E/M_E$ is unipotent \cite[Thm. 2.4]{Bri17}.
    If $E$ is perfect, $L_E=M_E\times U_E$, where $U_E$ is identified with the largest unipotent subgroup of $L_E$.
    For a group $M_E$ of multiplicative type, denote by $T_E$ its largest torus; the quotient $M_E/T_E$ is finite of multiplicative type.
    We say that $M_E$ is split if it is isomorphic to a finite product of copies of $\Gm$ and groups $\mu_r$.
    Every group of multiplicative type becomes split over a finite separable extension.

    Assume that $E$ has characteristic $p>0$.
    We say that $E$ has degree of imperfection one if $[E:E^p]=p$.
    A unipotent group is called split if it admits a finite filtration with successive quotients isomorphic to $\Ga$.
    For a unipotent group $U_E$, there is a finite subgroup $F_{U,E}$ such that $U_E/F_{U,E}$ is split.
    The group $F_{U,E}$ is a successive extension of $\alpha_p$ and twists of $(\BZ/p)^r$ for varying positive integers $r$ \cite[Thm. 5.4.8(iii)(b)]{Poo17}.
    A smooth connected unipotent group $U_E$ is called $E$-wound if every $E$-morphism $\mathbb A^1_E\to U_E$ is constant.
    Equivalently, $U_E$ contains no subgroup isomorphic to $\Ga$.

%% file: sect_constant.tex
\section{Reduction strategy for constant groups}\label{sect_constant_groups}

    In this section, we establish reductions for the finiteness of $\Sha^1_C(G)$ and the finite generation of $\CK^1_C(\CG)$ for constant groups.
    We first show that the former question can be studied using smooth groups and integral models.
    We then use classical Tate--Shafarevich groups to study constant torsors and compare the integral Tate--Shafarevich group with its image in geometric cohomology.
    These comparisons provide criteria for reducing both finiteness questions to the corresponding problems over an algebraically closed field.
    Throughout this section, $G_k$ is a commutative algebraic group over $k$, $\CG:=G_k\times_k C$ and $G:=G_k\times_k K$.

    \subsection{Passage to smooth groups}

        In this subsection, we reduce the finiteness of $\Sha^1_C(G)$ to the case of smooth groups.
        For this reduction, recall that \cite[Lem. C.4.1]{CGP15} gives a unique smooth closed $k$-subgroup $G_k^\sm\subseteq G_k$ such that $G_k^\sm(k^\prime)=G_k(k^\prime)$ for every separable field extension $k^\prime/k$.
        Since $C$ is geometrically reduced, the maximal smooth closed subgroup of $G=G_k\times_k K$ is $G^\sm=G_k^\sm\times_k K$.

        \begin{lemma}\label{lm_passage_smooth}
            The restriction map $H^1(K,G^\sm)\to H^1(K,G)$ carries $\Sha^1_C(G^\sm)$ isomorphically onto $\Sha^1_C(G)$.
        \end{lemma}

        \begin{proof}
            The proof is similar to that of \cite[Ex. C.4.3]{CGP15}.
            Let $T$ be a $G$-torsor over $K$ representing a class in $\Sha^1_C(G)$.
            Since $T(\hat K_c)\neq\emptyset$ and excellence of $\hat \CO_c$ ensures that $\hat K_c/K$ is separable, $T$ is obtained by descent to $K$ from the trivial $G_L$-torsor $G_L$ for some finite Galois extension $L/K$.
            Since $G_L$ is quasi-projective over $L$, Galois descent shows that $T$ is quasi-projective over $K$.
            
            We now construct an inverse map.
            Applying \cite[Lem. C.4.1]{CGP15} to $T$, we find that its unique geometrically reduced closed subvariety $T^\sharp$ is non-empty and is a $G^\sm$-torsor, since its formation is functorial in $T$ and commutes with products and separable extensions of the ground field.
            Moreover, separability of $\hat K_c/K$ gives $T^\sharp(\hat K_c)=T(\hat K_c)$ for all $c$, and these sets are non-empty for $c\in C^{(1)}$.
            Hence $T^\sharp$ represents a class in $\Sha^1_C(G^\sm)$.
            Composing the inclusion $T^\sharp\times G\to T\times G$ with the multiplication $T\times G\to T$ gives a $G^\sm$-equivariant map and hence a natural map from the contracted product $T^\sharp\times^{G^\sm}G$ to $T$; this is a morphism of $G$-torsors and therefore an isomorphism, so pushout along $G^\sm\to G$ sends the class of $T^\sharp$ in $\Sha^1_C(G^\sm)$ to the class of $T$ in $\Sha^1_C(G)$.
            The assignment $[T]\to [T^\sharp]$ induces a map $\Sha^1_C(G)\to \Sha^1_C(G^\sm)$ in the opposite direction, and the preceding construction shows that this map is the required inverse.
        \end{proof}

        \begin{remark}
            The proof shows that Lemma \ref{lm_passage_smooth} does not require the constancy assumption on $G$.
            In particular, $\Sha^1_C(G)$ depends only on the maximal smooth closed subgroup $G^\sm$ for any commutative group scheme of finite type over $K$.
            In the sequel, we work almost exclusively with constant groups and use the non-constant form of the lemma only when treating finite groups.
        \end{remark}

    \subsection{Passage to integral models}

        In this subsection, we compare locally trivial torsors over $C$ with those over $K$.
        The comparison is given by the natural restriction map \begin{equation*}
            r_\CG^i:\CK^i_C(\CG)\lra \Sha^i_C(G)
        \end{equation*} between the integral and generic Tate--Shafarevich groups introduced in Definition \ref{def_tate_sha_gp}.
        In what follows, we consider only the case $i=1$ and write $r_\CG:=r_\CG^1$.
        The use of integral Tate--Shafarevich groups follows the approach of Harari and Szamuely in the number field case \cite[Thm. 1.1]{HS22}.
        
        \begin{lemma}\label{lm_compair_sha_ker_sm}
            The map $r_\CG$ is surjective.
        \end{lemma}

        The proof of Lemma \ref{lm_compair_sha_ker_sm} rests on the following auxiliary lemma.

        \begin{lemma}\label{lm_excision}
            Let $C^\prime$ be an open subvariety of $C$.
            Then \begin{equation*}
                \ker(H^1(C^\prime,\CG)\lra\bigoplus_{c\in C\setminus C^\prime}H^1(\hat K_c,G)) \subseteq \im(H^1(C,\CG)\lra H^1(C^\prime,\CG)).
            \end{equation*}
        \end{lemma}

        \begin{proof}
            By \cite[Prop. III.0.3.c]{Mil06}, there is a localisation exact sequence \begin{equation*}
                H^1(C,\CG)\lra H^1(C^\prime,\CG)\lra \bigoplus_{c\in C\setminus C^\prime}H^2_c(C,\CG).
            \end{equation*}
            It therefore suffices to show that \begin{equation*}
                \ker(H^1(C^\prime,\CG)\lra\bigoplus_{c\in C\setminus C^\prime}H^1(\hat K_c,G)) \subseteq \ker(H^1(C^\prime,\CG)\lra \bigoplus_{c\in C\setminus C^\prime}H^2_c(C,\CG)).
            \end{equation*}
            Moreover, for any $c\in C\setminus C^\prime$, functoriality of the localisation exact sequence gives the following commutative diagram \begin{equation*}\xymatrix{
                H^1(C^\prime,\CG)\ar[r]\ar[d] & H^2_c(C,\CG)\ar[d] \\
                H^1(K_c,G)\ar[r]\ar[d] & H^2_c(\CO_c,\CG)\ar[d] \\
                H^1(\hat K_c,G)\ar[r] & H^2_c(\hat \CO_c,\CG).
            }\end{equation*}
            Excision in fppf cohomology, together with \cite[Lem. 2.9]{DH19} and passage to the limit over pointed \'etale neighbourhoods of $c$, gives an isomorphism $H^2_c(C,\CG)\simeq H^2_c(\CO_c,\CG)$.
            It therefore suffices to prove that $H^2_c(\CO_c,\CG)\to H^2_c(\hat\CO_c,\CG)$ is injective.

            Note that $H^r_c(\CO_c,-)=\Ext^r_{\CO_c}(i_*\BZ,-)$, where $i:c\to\CO_c$.
            Since $G_k$ fits into the following extension \begin{equation*}
                0\lra L_k\lra G_k\lra A_k\lra 0,
            \end{equation*} where $A_k$ is an abelian variety over $k$ and $L_k$ is an affine commutative algebraic group over $k$, we obtain the following canonical commutative diagram with exact rows \begin{equation*}\xymatrix{
                H^1_c(\CO_c,\CA)\ar[r]\ar[d] & H^2_c(\CO_c,\CL)\ar[r]\ar[d] & H^2_c(\CO_c,\CG)\ar[r]\ar[d] & H^2_c(\CO_c,\CA)\ar[d] \\
                H^1_c(\hat \CO_c,\CA)\ar[r] & H^2_c(\hat \CO_c,\CL)\ar[r] & H^2_c(\hat \CO_c,\CG)\ar[r] & H^2_c(\hat \CO_c,\CA)
            }\end{equation*}
            The second vertical map is an isomorphism by \cite[Lem. 2.6]{DH19}.
            It therefore suffices to show that the first vertical map is surjective and the last vertical map is injective.
            Applying the localisation exact sequence once more gives the following commutative diagram with exact rows \begin{equation*}\xymatrix@C=4ex{
                H^0(\CO_c,\CA)\ar[r]\ar[d] & H^0(K_c,A)\ar[r]\ar[d] & H^1_c(\CO_c,\CA)\ar[r]\ar[d] & H^1(\CO_c,\CA)\ar[r]\ar[d] & H^1(K_c,A)\ar[r]\ar[d] & H^2_c(\CO_c,\CA)\ar[r]\ar[d] & H^2(\CO_c,\CA)\ar[d] \\
                H^0(\hat \CO_c,\CA)\ar[r] & H^0(\hat K_c,A)\ar[r] & H^1_c(\hat \CO_c,\CA)\ar[r] & H^1(\hat \CO_c,\CA)\ar[r] & H^1(\hat K_c,A)\ar[r] & H^2_c(\hat \CO_c,\CA)\ar[r] & H^2(\hat \CO_c,\CA)
            }\end{equation*}
            In each row, the first map is an isomorphism by the valuative criterion for properness of $\CA$.
            Since a torsor under $\CA$ over either local ring is proper, a section over the fraction field extends to a section over the local ring by the same criterion.
            Thus the fourth map is therefore injective in each row.
            Hence $H^1_c(\CO_c,\CA)\simeq H^1_c(\hat \CO_c,\CA)=0$.
            The following observations therefore imply that the sixth vertical map is injective 
            \begin{enumerate}[(i)]
                \item $H^i(\CO_c,\CA)\simeq H^i(\hat \CO_c,\CA)\simeq H^i(k(c),A_k)$ for $i=1,2$ by \cite[Coro. 3.4]{Toe11}.
                \item $H^1(K_c,A)\to H^1(\hat K_c,A)$ is injective by \cite[Coro. 1.2.1]{MB12} \qedhere
            \end{enumerate}
        \end{proof}

        \begin{remark}\label{rmk_excision}
            The proof of Lemma \ref{lm_excision} shows that its conclusion holds more generally whenever $\CG$ fits into an exact sequence \begin{equation*}
                0\lra \CL\lra \CG\lra \CA\lra 0,
            \end{equation*} where $\CA$ is an abelian scheme over $C$ and $\CL$ is an affine group scheme over $C$.
            In the constant case considered here, such a presentation is provided by the Chevalley decomposition of $G_k$.
            Note, however, that over an imperfect field the affine part need not be smooth, even when $G$ itself is smooth.
        \end{remark}

        \begin{proof}[Proof of Lemma \ref{lm_compair_sha_ker_sm}]
            By Lemma \ref{lm_passage_smooth}, we may assume that $G_k$ is smooth.
            Each element of $\Sha^1_C(G)$ lifts to a locally trivial class in $H^1(C^\prime,\CG)$ for some open subvariety $C^\prime\subseteq C$, and hence to a locally trivial class in $H^1(C,\CG)$ by Lemma \ref{lm_excision}.
            It therefore suffices to prove the injectivity of \begin{equation*}
                H^1(\hat \CO_c,\CG)\lra H^1(\hat K_c,G)
            \end{equation*} for each $c\in C^{(1)}$, and this follows immediately from \cite[Thm. 1.1.1]{BCS25}.
        \end{proof}

        By the valuative criterion for properness, a generic section of a proper torsor over the smooth curve $C$ extends uniquely to a section over $C$.
        This gives the following lemma.

        \begin{lemma}\label{lm_compair_sha_ker_prop}
            Suppose that $\CG$ is proper.
            Then $r_\CG$ is injective. \qed
        \end{lemma}

        \begin{remark}
            In fact, properness alone implies that $r_\CG$ is injective, without any constancy assumption on $G$.
            If $G$ is constant, or more generally if $\CG$ satisfies the hypotheses of Remark \ref{rmk_excision}, then the comparison map $r_\CG$ is an isomorphism.
        \end{remark}

    \subsection{Passage to constant parts}

        In this subsection, we obtain arithmetic estimates for the contribution of torsors defined over $k$.

        \begin{definition}
            Let $G_k$ be a commutative group scheme over $k$, and let $\Sigma\subseteq\Omega_k$ be a finite set of places of $k$.
            We define the classical Tate--Shafarevich group of $G_k$ outside $\Sigma$ by \begin{equation*}
                \Sha^i_\Sigma(k,G_k):=\ker(H^i(k,G_k)\lra\prod_{v\notin\Sigma}H^i(\hat k_v,G_k))
            \end{equation*} for each $i\geq0$.
            In particular, $\Sha^i(k,G_k):=\Sha^i_\emptyset(k,G_k)$.
        \end{definition}

        If a class in $\Sha^1_C(G)$ is represented by $T_k\times_k K$ for a $G_k$-torsor $T_k$ over $k$, then $[T_k]$ lies in $\Sha^1_\Sigma(k,G_k)$ for a suitable finite set of places $\Sigma$, as we shall see below.
        For an abelian variety $A_k$, a classical theorem of Lang and Tate asserts that $\Sha^1_\Sigma(k,A_k)$ has finite $m$-torsion whenever $k$ is an $m$-global field and $\Sigma$ is finite (cf. \cite[Thm. 5]{LT58}).
        The $m$-global condition concerns good reduction of abelian varieties at almost all places and finiteness of abelian extensions of exponent dividing $m$ unramified outside a fixed finite set of places (see \cite[\S5]{LT58} for the precise definition).
        In our setting, this theorem applies to every positive integer $m$ prime to $p$.

        For linear groups, the finiteness of the classical Tate--Shafarevich group depends on whether exceptional places are allowed.
        When $\Sigma=\emptyset$, Oesterl\'e proves that $\Sha^1(k,L_k)$ is finite for connected solvable linear groups (cf. \cite[IV, \S2.6(a)]{Oes84}).
        Conrad states a more general finiteness result for arbitrary linear groups and any finite set of places $\Sigma$ (cf. \cite[Thm. 1.3.3(a)]{Con12a}).
        However, Rosengarten points out that Conrad's argument applies only when $\Sigma=\emptyset$ and gives a counterexample in characteristic $2$ with $\Sigma\neq\emptyset$, even when $L_k$ is smooth (cf. \cite[Coro. 5.19]{Ros21}).
        Thus, $\Sha^1_\Sigma(k,L_k)$ need not be finite when exceptional places are allowed.

        As we shall see, these prime-to-$p$ estimates suffice to control the constant torsors in $\Sha^1_C(G)$ when $C$ contains a closed point of degree prime to $p$.
        This motivates the condition $p\nmid d_C$ in our main theorems.

        \vspace{0.5em}
        We first investigate the obstruction to exactness in the sequence of classical Tate--Shafarevich groups arising from an extension.
        Let $0\to N_k\to G_k\stackrel{\pi}{\to} H_k\to 0$ be an extension of commutative algebraic groups over $k$.
        Consider the following commutative diagrams with exact rows and columns \begin{equation*}\xymatrix{
            & \ker(\eta_{\Sigma,\pi})\ar[r]\ar[d] & \Sha^1_\Sigma(k,G_k)\ar[r]^-{\eta_{\Sigma,\pi}}\ar[d] & \Sha^1_\Sigma(k,H_k)\ar[d] \\
            0\ar[r] & \ker(H^1(k,\pi))\ar[r]\ar[d] & H^1(k,G_k)\ar[r]^-{H^1(k,\pi)}\ar[d] & H^1(k,H_k)\ar[d] \\
            0\ar[r] & \ker(H^1(k^\Sigma,\pi))\ar[r] & \prod\limits_{v\notin\Sigma}H^1(\hat k_v,G_k)\ar[r]^-{H^1(k^\Sigma,\pi)} & \prod\limits_{v\notin\Sigma}H^1(\hat k_v,H_k)
        }\end{equation*} and \begin{equation}\label{eq_sha_exact_direct_prod}\begin{aligned}\xymatrix{
            & & \Sha^1_\Sigma(k,N_k)\ar[r]\ar[d] & \ker(\beta_{\Sigma,\pi})\ar[d] \\
            0\ar[r] & H_k(k)/\pi(G_k(k))\ar[r]^-\delta\ar[d]^-{\alpha_{\Sigma,\pi}} & H^1(k,N_k)\ar[r]^-j\ar[d]^-{\theta_{\Sigma,N_k}} & H^1(k,N_k)/\delta(H_k(k))\ar[r]\ar[d]^-{\beta_{\Sigma,\pi}} & 0 \\
            0\ar[r] & \prod\limits_{v\notin\Sigma}H_k(\hat k_v)/\pi(G_k(\hat k_v))\ar[r]^-\delta\ar[d] & \prod\limits_{v\notin\Sigma}H^1(\hat k_v,N_k)\ar[r]\ar[d] & \prod\limits_{v\notin\Sigma}H^1(\hat k_v,N_k)/\delta(H_k(\hat k_v))\ar[r] & 0 \\
            & \cok(\alpha_{\Sigma,\pi})\ar[r]^-{\gamma_{\Sigma,\pi}} & \cok(\theta_{\Sigma,N_k}),
        }\end{aligned}\end{equation} where the cohomology exact sequences identify the last non-zero column of \eqref{eq_sha_exact_direct_prod} with the first non-zero column of the preceding diagram, so that $H^1(k,N_k)/\delta(H_k(k))$ is identified with the subgroup $\ker(H^1(k,\pi))$ of $H^1(k,G_k)$.
        When $N_k$ is smooth connected, by \cite[Lem. 6.2.1]{Con12a} the image of $\theta_{\Sigma,N_k}$ is zero for all but finitely many $v\notin\Sigma$.
        Thus \begin{equation*}
            \Sha^1_\Sigma(k,N_k)=\ker(H^1(k,N_k)\lra\bigoplus_{v\notin\Sigma}H^1(\hat k_v,N_k)).
        \end{equation*} 
        An element $\tau\in \Sha^1_\Sigma(k,G_k)\subseteq H^1(k,G_k)$ lies in $\ker(\eta_{\Sigma,\pi})$ if and only if it is in the image of the natural map $j:H^1(k,N_k)\to H^1(k,G_k)$.
        An element $\sigma\in H^1(k,N_k)$ satisfies $j(\sigma)\in\ker(\eta_{\Sigma,\pi})$ if and only if $\theta_{\Sigma,N_k}(\sigma)\in \bigoplus_{v\notin\Sigma}H^1(\hat k_v,N_k)$ maps to zero in $\bigoplus_{v\notin\Sigma}H^1(\hat k_v,G_k)\subseteq \prod_{v\notin\Sigma}H^1(\hat k_v,G_k)$.
        Denote by $\bA_k^\Sigma$ the adeles of $k$ away from $\Sigma$.
        By Lang's theorem, we may replace the second short exact sequence in \eqref{eq_sha_exact_direct_prod} by the corresponding sequence of adelic subgroups, giving the diagram \begin{equation}\label{eq_sha_exact_direct_sum}\begin{aligned}\xymatrix{
            & & \Sha^1_\Sigma(k,N_k)\ar[r]\ar[d] & \ker(\beta_{\Sigma,\pi})\ar[d] \\
            0\ar[r] & H_k(k)/\pi(G_k(k))\ar[r]^-\delta\ar[d]^-{\alpha_{\Sigma,\pi}} & H^1(k,N_k)\ar[r]^-j\ar[d]^-{\theta_{\Sigma,N_k}} & H^1(k,N_k)/\delta(H_k(k))\ar[r]\ar[d]^-{\beta_{\Sigma,\pi}} & 0 \\
            0\ar[r] & H_k(\bA_k^\Sigma)/\pi(G_k(\bA_k^\Sigma))\ar[r]^-\delta\ar[d] & \bigoplus\limits_{v\notin\Sigma}H^1(\hat k_v,N_k)\ar[r]\ar[d] & \bigoplus\limits_{v\notin\Sigma}H^1(\hat k_v,N_k)/\delta(H_k(\bA_k^\Sigma))\ar[r] & 0 \\
            & \cok(\alpha_{\Sigma,\pi})\ar[r]^-{\gamma_{\Sigma,\pi}} & \cok(\theta_{\Sigma,N_k}).
        }\end{aligned}\end{equation}
        Applying the snake lemma to the two short exact rows of \eqref{eq_sha_exact_direct_sum} gives a boundary map $\varepsilon_{\Sigma,\pi}:\ker(\beta_{\Sigma,\pi})\to\ker(\gamma_{\Sigma,\pi})$.
        Writing the resulting exact sequence as two short exact sequences gives the following diagram \begin{equation}\label{eq_classical_sha_obstruction_diagram}\begin{aligned}\xymatrix{
            \ker(\alpha_{\Sigma,\pi})\ar@{^(->}[r] & \Sha^1_\Sigma(k,N_k)\ar@{->>}[r] & \ker(\varepsilon_{\Sigma,\pi})\ar@{^(->}[d] \\
            & & \ker(\beta_{\Sigma,\pi})\ar@{^(->}[r]\ar@{->>}[d]^-{\varepsilon_{\Sigma,\pi}} & \Sha^1_\Sigma(k,G_k)\ar[r]^-{\eta_{\Sigma,\pi}} & \Sha^1_\Sigma(k,H_k) \\
            & & \ker(\gamma_{\Sigma,\pi})
        }\end{aligned}\end{equation} with exact rows and column, which shows that $\ker(\gamma_{\Sigma,\pi})$ is precisely the obstruction to the exactness of the sequence \begin{equation*}
            \Sha^1_\Sigma(k,N_k)\lra \Sha^1_\Sigma(k,G_k)\lra \Sha^1_\Sigma(k,H_k).
        \end{equation*}
        The following lemma provides a criterion for the finiteness of this obstruction.

        \begin{lemma}\label{lm_sha_exact_constant}
            Let $0\to N_k\to G_k\stackrel{\pi}{\to} H_k\to 0$ be an exact sequence of commutative algebraic groups over $k$, and let $\Sigma$ be a finite set of places of $k$.
            Suppose that $N_k$ is smooth connected.
            Then there is a finite set $\Sigma_0$ containing $\Sigma$ such that
            \begin{enumerate}[(i)]
                \item $\ker(\gamma_{\Sigma_0,\pi})$ is finite if $H_k$ is affine.
                \item $\ker(\gamma_{\Sigma_0,\pi})$ is zero if $H_k$ is proper.
            \end{enumerate}
            Moreover, the finiteness of $\Sha^1_{\Sigma_0}(k,N_k)$ and $\Sha^1_{\Sigma_0}(k,H_k)$ implies the finiteness of $\Sha^1_{\Sigma_0}(k,G_k)$.
        \end{lemma}

        \begin{proof}
            Consider the descent set \begin{equation*}
                H_k(\bA_k^\Sigma)^\pi:=\{\{P_v\}\in H_k(\bA_k^\Sigma):[(G_k)_{\{P_v\}}]\in\im(\theta_{\Sigma,N_k})\}
            \end{equation*} associated with the $N_k$-torsor $\pi:G_k\to H_k$, where $(G_k)_{\{P_v\}}$ is the fibre of $\pi$ at $\{P_v\}$; in terms of twists, this set is \begin{equation*}
                H_k(\bA_k^\Sigma)^\pi=\bigcup_{\sigma\in H^1(k,N_k)}\pi^\sigma(G_k^\sigma(\bA_k^\Sigma)).
            \end{equation*}
            Then \begin{equation*}
                \ker(\gamma_{\Sigma,\pi})=\pi(G_k(\bA_k^\Sigma))\setminus H_k(\bA_k^\Sigma)^\pi/H_k(k).
            \end{equation*}

            In case (i), since $N_k$ is smooth connected, $\pi(G_k(\bA_k^\Sigma))$ is open in $H_k(\bA_k^\Sigma)$ by \cite[Thm. 4.5]{Con12b}, and hence contains some compact open subgroup $H^\prime$.
            By \cite[Thm. 1.3.1]{Con12a}, the set $H^\prime\setminus H_k(\bA_k^\Sigma)/H_k(k)$ is finite.
            Thus $\ker(\gamma_{\Sigma,\pi})$ is finite.

            In case (ii), choose $\Sigma_0$ large enough that the given extension of $k$-groups extends to an extension \begin{equation*}
                0\lra \CN_k\lra \CG_k\lra \CH_k\lra 0
            \end{equation*} of commutative group schemes of finite type over $U:=X\setminus\Sigma_0$, with $\CN_k$ smooth connected and $\CH_k$ proper.
            Lang's theorem and Hensel's lemma therefore imply that the induced sequence on $\hat \CO_v$-points is exact for all $v\notin\Sigma_0$.
            For such $v$, we have $\CH_k(\hat \CO_v)=\CH_k(\hat k_v)$, so the sequence is also exact on $\hat k_v$-points for all $v\notin \Sigma_0$.
            Therefore, $\ker(\gamma_{\Sigma_0,\pi})=0$.
        \end{proof}

        The preceding lemma yields the following description of the $m$-torsion in the classical Tate--Shafarevich groups.

        \begin{lemma}\label{lm_torsion_quotient}
            Let $M$ be a torsion abelian group, and let $m$ be a positive integer.
            Suppose that $M[m]$ is finite.
            Then $N/mN$ is finite for every subgroup $N\subseteq M$.
        \end{lemma}

        \begin{proof}
            Let $H$ be a finite subgroup of $N/mN$.
            Lifts of a finite generating set of $H$ generate a finite subgroup $F$ of the torsion group $N$.
            The restriction of the quotient map induces a surjection $F/mF\to H$, so \begin{equation*}
                \#H\leq\#(F/mF)=\#F[m]\leq\#M[m].
            \end{equation*}
            Since every finite subset of $N/mN$ is contained in a finite subgroup, this bound gives $\#(N/mN)\leq\#M[m]$.
        \end{proof}

        \begin{corollary}\label{coro_classical_sha_fini}
            Let $\Sigma$ be a finite set of places of $k$.
            Then $\Sha^1_\Sigma(k,G_k)$ has finite $m$-torsion for all $m$ prime to $p$.
        \end{corollary}

        \begin{proof}
            When $G_k$ is affine, \cite[Ex. C.4.3]{CGP15} gives a maximal smooth closed subgroup $G_k^\sm$ of $G_k$ such that $\Sha^1_\Sigma(k,G_k^\sm)\simeq \Sha^1_\Sigma(k,G_k)$.
            Write $G_k^\sm$ as an extension of a finite group $F_k$ by its identity component $(G_k^\sm)^\circ$.
            After enlarging $\Sigma$, we obtain from Lemma \ref{lm_sha_exact_constant}(ii) the short exact sequence \begin{equation*}
                    0\lra \ker\!\left(\Sha^1_\Sigma(k,(G_k^\sm)^\circ)\to\Sha^1_\Sigma(k,G_k^\sm)\right)\lra \Sha^1_\Sigma(k,(G_k^\sm)^\circ)\lra \ker\!\left(\Sha^1_\Sigma(k,G_k^\sm)\to\Sha^1_\Sigma(k,F_k)\right)\lra 0.
            \end{equation*}
            The snake lemma applied to the diagram given by multiplication by $m$ on this sequence yields the exact sequence \begin{equation*}
                \Sha^1_\Sigma(k,(G_k^\sm)^\circ)[m]\lra \ker\!\left(\Sha^1_\Sigma(k,G_k^\sm)[m]\to \Sha^1_\Sigma(k,F_k)[m]\right)\lra \ker\!\left(\Sha^1_\Sigma(k,(G_k^\sm)^\circ)\to \Sha^1_\Sigma(k,G_k^\sm)\right)/m,
            \end{equation*} where the last group is finite because its numerator is contained in the image of the boundary map from the finite group $F_k(k)$.
            Moreover, $\Sha^1_\Sigma(k,F_k)[m]$ is finite for $p\nmid m$.
            It therefore suffices to consider affine smooth connected $G_k$.
            In this case, we consider the following exact sequence \begin{equation}
                0\lra \Sha^1(k,G_k)\lra \Sha^1_\Sigma(k,G_k)\lra \prod_{v\in \Sigma}H^1(\hat k_v,G_k).
            \end{equation}
            The first group is finite by \cite[IV, \S2.6(a)]{Oes84}.
            To treat the last group, we claim that $H^1(\hat k_v,G_k)$ has finite $m$-torsion for all $p\nmid m$.
            Suppose that $0\to N_k\to G_k\to H_k\to 0$ is an exact sequence of $k$-groups.
            Then \begin{equation*}
                H^1(\hat k_v,N_k)[m]\lra \ker(H^1(\hat k_v,G_k)[m]\to H^1(\hat k_v,H_k)[m])\lra K_0/m
            \end{equation*} is exact as well, where $K_0:=\ker(H^1(\hat k_v,N_k)\to H^1(\hat k_v,G_k))$.
            Since $H^1(\hat k_v,N_k)$ is a torsion group, Lemma \ref{lm_torsion_quotient} implies that $K_0/m$ is finite if $H^1(\hat k_v,N_k)[m]$ is finite.
            Thus, to show the finiteness of $H^1(\hat k_v,G_k)[m]$, it suffices to show the finiteness of $H^1(\hat k_v,N_k)[m]$ and $H^1(\hat k_v,H_k)[m]$.
            Using the structure of commutative affine groups recalled in Section \ref{sect_notation_and_preliminaries}, the finiteness of $H^1(\hat k_v,G_k)[m]$ follows from the finiteness of $H^1(\hat k_v,T_k)$ (see \cite[Thm. 5.12.24(a)]{Poo17}), the triviality of $H^1(\hat k_v,\Ga)$, and the finiteness of $H^1(\hat k_v,F_k)[m]$ (see \cite[Coro. I.2.3]{Mil06}).
            Therefore, $\Sha^1_\Sigma(k,G_k)$ is of finite exponent and has finite $m$-torsion for all $p\nmid m$.

            For general $G_k$, the same reduction allows us to assume that $G_k$ is smooth connected.
            By \cite[Thm. 3.1.5]{Con12a}, $G_k$ is an extension of its affinisation $L_k$ by its anti-affine subgroup $B_k$, which is also a semi-abelian variety.
            Applying the snake lemma to multiplication by $m$ on the first row of \eqref{eq_classical_sha_obstruction_diagram} and taking $m$-torsion in its second row and exact column gives the following diagram with exact rows and column \begin{equation*}\xymatrix{
                \Sha^1_\Sigma(k,B_k)[m]\ar[r] & \ker(\varepsilon_{\Sigma,\pi})[m]\ar[r]\ar[d] & \ker(\alpha_{\Sigma,\pi})/m \\
                0\ar[r] & \ker(\beta_{\Sigma,\pi})[m]\ar[r]\ar[d] & \Sha^1_\Sigma(k,G_k)[m]\ar[r] & \Sha^1_\Sigma(k,L_k)[m] \\
                & \ker(\gamma_{\Sigma,\pi})[m].
            }\end{equation*}
            Since $\ker(\alpha_{\Sigma,\pi})$ is contained in the torsion group $\Sha^1_\Sigma(k,B_k)$, Lemma \ref{lm_torsion_quotient} implies that $\ker(\alpha_{\Sigma,\pi})/m$ is finite if $\Sha^1_\Sigma(k,B_k)[m]$ is finite.
            Since $\Sha^1_\Sigma(k,L_k)[m]$ is finite for all $m$ prime to $p$, Lemma \ref{lm_sha_exact_constant}(i) reduces the problem to the finiteness of $\Sha^1_\Sigma(k,B_k)[m]$ for all $m$ prime to $p$.
            Write $B_k$ as an extension of its abelian quotient $A_k$ by a torus $T_k$.
            For $\Sigma$ sufficiently large, Lemma \ref{lm_sha_exact_constant}(ii) shows that \begin{equation*}
                \ker(\Sha^1_\Sigma(k,B_k)[m]\lra \Sha^1_\Sigma(k,A_k)[m])
            \end{equation*} is a subgroup of a quotient group of the finite group $\Sha^1_\Sigma(k,T_k)$.
            Since $\Sha^1_\Sigma(k,A_k)[m]$ is finite for $p\nmid m$ by \cite[Thm. 5]{LT58}, we conclude that $\Sha^1_\Sigma(k,B_k)[m]$ is finite as well.
        \end{proof}

    \subsection{Passage to geometric cohomology}

        In this subsection, we study the kernel of restriction from the integral Tate--Shafarevich group to geometric cohomology over $\bar k$.
        Let $f:C\to k$ be the structure morphism.
        Denote by $\rho_\CG:H^1(k,G_k)\to H^1(C,\CG)$ the homomorphism induced by $f$.
        The Leray spectral sequence yields the following commutative diagram with exact row and column \begin{equation}\label{eq_leray_ss_K}\begin{aligned}\xymatrix{
            & H^1(k,f_*f^*G_k/G_k) & \CK^1_C(\CG)\ar@{^(->}[d]\ar[r]^-{b_\CG} & \CK^1_{\bar C}(\CG)\ar@{^(->}[d] \\
            0\ar[r] & H^1(k,f_*f^*G_k)\ar[r]\ar[u] & H^1(C,\CG)\ar[r]\ar[dr] & H^1(\bar C,\CG) \\
            & H^1(k,G_k)\ar[u]\ar[ur]^-{\rho_\CG}\ar[dr] & & H^1(\hat \CO_c,\CG)\ar@{->>}[dl] \\
            & & H^1(k(c),G_k).
        }\end{aligned}\end{equation}
        It follows that \begin{equation*}
            \im(\rho_\CG)\cap \CK^1_C(\CG)\subseteq \rho_\CG(\ker(H^1(k,G_k)\lra \prod_{c\in C^{(1)}}H^1(k(c),G_k))).
        \end{equation*}      
        By the Lang--Weil estimate and Hensel's lemma, there is a finite set $\Sigma\subseteq\Omega_k$ such that $C(k_v)\neq\emptyset$ for all $v\notin\Sigma$.
        Since $k_v$ is algebraic over $k$, each such point in $C(k_v)$ must factor through some $k(c)$ with $c\in C^{(1)}$.
        It follows that there is a finite set $\Sigma\subseteq\Omega_k$ such that \begin{equation*}
            \ker(H^1(k,G_k)\lra \prod_{c\in C^{(1)}}H^1(k(c),G_k)) \subseteq \Sha_\Sigma^1(k,G_k).
        \end{equation*}

        \begin{definition}\label{def_condition_dagger}
            Let $C$ be a $k$-curve and $G_k$ be a $k$-group.
            We say that the pair $(C,G_k)$ satisfies $(\dagger)$ if one of the following conditions holds
            \begin{enumerate}[(i)]
                \item $p\nmid d_C$;
                \item $C(\hat k_v)\neq\emptyset$ for all $v\in\Omega_k$, and $G_k$ is affine;
                \item $C(\hat k_v)\neq\emptyset$ for all $v\in\Omega_k$, and $\Sha^1(k,G_k)$ is finite.
            \end{enumerate}
        \end{definition}
        
        \begin{lemma}\label{lm_constant_fini}
            Suppose that the pair $(C,G_k)$ satisfies $(\dagger)$.
            Then $\im(\rho_\CG)\cap \CK^1_C(\CG)$ is finite.
        \end{lemma}

        \begin{proof}
            Let $G_k^\sm$ be the unique smooth closed subgroup of $G_k$ supplied by \cite[Lem. C.4.1]{CGP15}, characterised by $G_k^\sm(k^\prime)=G_k(k^\prime)$ for every separable extension field $k^\prime/k$.
            We claim that $\im(\rho_{\CG^\sm})\cap \CK^1_C(\CG^\sm)$ is isomorphic to $\im(\rho_\CG)\cap \CK^1_C(\CG)$.
            Indeed, for every $G_k$-torsor $T_k$ over $k$ representing a class in $\im(\rho_\CG)\cap \CK^1_C(\CG)$, the non-emptiness of $T_k(\hat K_c)$ and the separability of the tower $\hat K_c/K/k$ allow us to apply \cite[Lem. C.4.1]{CGP15} again to conclude that the unique geometrically reduced closed subvariety $T_k^\sharp$ is non-empty and hence is a $G_k^\sm$-torsor.
            Moreover, pushing out $T_k^\sharp$ along $G_k^\sm\to G_k$ gives $T_k$, so the assignment $T_k\to T_k^\sharp$ is inverse to pushout and induces an isomorphism.
            We may therefore assume that $G_k$ is smooth.

            In this case, let $\Sigma$ be the set of places $v$ of $k$ such that $C(k_v)=\emptyset$.
            The above discussion shows that \begin{equation*}
                \im(\rho_\CG)\cap \CK^1_C(\CG) \subseteq \rho_\CG(\ker(H^1(k,G_k)\lra\prod_{c\in C^{(1)}}H^1(k(c),G_k)))\subseteq \rho_\CG(\Sha^1_\Sigma(k,G_k)).
            \end{equation*}
            Note that the middle group is killed by $d_C$.
            In case (i), Corollary \ref{coro_classical_sha_fini} gives the finiteness of $\Sha^1_\Sigma(k,G_k)[d_C]$.
            In cases (ii) and (iii), we may take $\Sigma=\emptyset$, so $\Sha^1_\Sigma(k,G_k)$ is finite by \cite[IV, \S2.6(a)]{Oes84} in case (ii) and by assumption in case (iii).
        \end{proof}

        In view of \eqref{eq_leray_ss_K} and Lemma \ref{lm_constant_fini}, the following lemmas allow us to determine $\ker(b_\CG)$ in several important cases.

        \begin{lemma}\label{lm_repre_alb}
            Denote by $f$ the structure morphism of $C$.
            Suppose that $C$ is proper and $C(k)\neq\emptyset$.
            Then $f_*f^*A_k/A_k\simeq \BHom_k(\Alb_C,A_k)$ is an \'etale $k$-group scheme.
        \end{lemma}

        \begin{proof}
            Since $C$ is proper, \cite[Thm. 5.23]{FGA} shows that the sheaf $f_*f^*A_k=\CHom_{k}(C,A_k)$ is represented by a $k$-scheme.
            Fix $c_0\in C(k)$, and consider the evaluation morphism \begin{equation*}
                \ev_{c_0}:\BHom_k(C,A_k)\lra A_k,\qquad g\mapsto g(c_0).
            \end{equation*}
            By \cite[Prop. 3.4.2]{Ser06}, the tangent space of $\BHom_k(C,A_k)$ at $g$ is identified with $H^0(C,g^*T_{A_k})$.
            Since $T_{A_k}\simeq \CO_{A_k}\otimes_k\Lie(A_k)$ is trivial, we obtain \begin{equation*}
                T_g\BHom_k(C,A_k)\simeq H^0(C,\CO_C)\otimes_k\Lie(A_k)\simeq \Lie(A_k)
            \end{equation*} as $C$ is proper and geometrically integral over $k$.
            Thus \begin{equation*}
                \drv(\ev_{c_0})=\drv(t_{g(c_0)}):\Lie(A_k)\stackrel{\sim}{\lra}\Lie(A_k)
            \end{equation*} is the differential of the translation at $g(c_0)$.
            After base change to $\bar k$, translations of any morphism $g$ give a section of $\ev_{c_0}$ through $g$, namely $a\mapsto t_{a-g(c_0)}\circ g$.
            Hence the local dimension of $\BHom_{\bar k}(C_{\bar k},A_{\bar k})$ at $g$ is at least $\dim(A_k)$ and equals its tangent-space dimension.
            Its local ring at $g$ is therefore regular.
            Thus $\BHom_k(C,A_k)$ is smooth over $k$.
            Since $A_k$ is smooth and the differential of $\ev_{c_0}$ is an isomorphism at every geometric point, $\ev_{c_0}$ is \'etale.

            Now let $S$ be a $k$-scheme.
            For any $g:C_S\to A_S$, let $a_0:=g(c_0)\in A_S(S)$.
            Let $t_{a_0}:A_S\to A_S$ be translation by $a_0$, and set $g_0:=t_{a_0}^{-1}\circ g$.
            Since $g_0(c_0)=0$, \cite[Thm. VI.3.3(iii)]{Gro62} gives a unique $S$-homomorphism $\tilde{g}:(\Alb_C)_S\to A_S$ such that $g_0=\tilde{g}\circ \alpha_C$, where $\alpha_C$ denotes the Albanese morphism normalised at $c_0$.
            Thus each $g$ factors uniquely as the composition $t_{a_0}\circ\tilde{g}\circ\alpha_C$.
            This gives the following exact sequence of abelian groups \begin{equation*}
                0\lra A_S(S)\lra\Hom_S(C_S,A_S)\lra \Hom_S((\Alb_C)_S,A_S)\lra 0,
            \end{equation*} where the first map sends a section to the corresponding constant morphism and the last map is given by $g\mapsto\tilde{g}$.
            By the Yoneda lemma, the quotient sheaf $f_*f^*A_k/A_k$ is represented by $\BHom_k(\Alb_C,A_k)$, which is the fibre of the \'etale morphism $\ev_{c_0}$ over $0$ and is therefore \'etale over $k$.
        \end{proof}

        \begin{lemma}\label{lm_global_function_constant}
            Denote by $f$ the structure morphism of $C$.
            Then $f_*f^*G_k/G_k$ is \begin{enumerate}[(i)]
                \item zero, if $G_k$ is finite \'etale; or
                \item an \'etale $k$-group scheme with finitely generated geometric points, if $C$ is proper.
            \end{enumerate}
            Consequently, $H^1(k,f_*f^*G_k/G_k)$ is finite.
        \end{lemma}

        \begin{proof}
            In case (i), it suffices to assume that $k$ is algebraically closed.
            Then $G_{\bar k}$ is a constant $\bar k$-group, so geometric connectedness of $C$ implies that the quotient vanishes.

            In case (ii), the formation of $f_*f^*G_k/G_k$ commutes with separable extensions of the base field by flat base change, and \'etaleness descends under faithfully flat field extensions.
            We may therefore assume that $C(k)\neq\emptyset$.
            Since $C$ is proper and $G_k$ is quasi-projective, \cite[Thm. 5.23]{FGA} shows that $f_*f^*G_k$ is represented by a $k$-group scheme.
            By \cite[Thm. 2.3]{Bri17}, $G_k$ fits into the extension \begin{equation*}
                0\lra L_k\lra G_k\lra A_k\lra 0,
            \end{equation*} where $L_k$ is linear and $A_k$ is an abelian variety.
            Since ${f_U}_*\CO_{C_U}\simeq\CO_U$ for every fppf cover $U\to k$ by flat base change, we have $f_*f^*L_k/L_k=0$.
            Consequently, this exact sequence induces a closed immersion \begin{equation*}
                f_*f^*G_k/G_k\lhook\joinrel\longrightarrow f_*f^*A_k/A_k.
            \end{equation*}
            By Lemma \ref{lm_repre_alb}, $f_*f^*A_k/A_k$ is \'etale over $k$, so its closed subgroup $f_*f^*G_k/G_k$ is \'etale as well.
            Moreover, its group of geometric points is a subgroup of $\Hom_{k^\se}(\Alb_{C_{k^\se}},A_{k^\se})$, which is a free abelian group of finite rank; see \cite[\S 1]{Zar14}.
            Hence its group of geometric points is finitely generated.
            It follows that $H^1(k,f_*f^*G_k/G_k)$ is finite.
        \end{proof}

        Recall that $\CK^1_{\bar C}(\CG)^{\bar k/k}$ denotes the image of the restriction map $b_\CG:\CK^1_C(\CG)\to\CK^1_{\bar C}(\CG)$.

        \begin{proposition}\label{prop_geometric_integral_reduction}
            Suppose that the hypotheses of Lemmas \ref{lm_constant_fini} and \ref{lm_global_function_constant} hold.
            Then $\ker(b_\CG)$ is finitely generated, and $\CK^1_C(\CG)$ is finitely generated if and only if $\CK^1_{\bar C}(\CG)^{\bar k/k}$ is finitely generated.
        \end{proposition}

        \begin{proof}
            Under these hypotheses, \eqref{eq_leray_ss_K} shows that $\ker(b_\CG)$ is finitely generated.
            The equivalence follows from the exact sequence of the kernel, source and image of $b_\CG$.
        \end{proof}

%% file: sect_linear.tex
\section{Tate--Shafarevich groups of linear groups}\label{sect_linear_groups}

    We study Tate--Shafarevich groups for two classes of linear groups, namely finite groups and groups of multiplicative type.
    For finite groups, we prove that the Tate--Shafarevich group vanishes without any constancy assumption.
    For constant groups of multiplicative type, we establish the finite generation of $\CK^1_C(\CM)$ and hence the finiteness of $\Sha^1_C(M)$.
    For a linear $k$-group scheme $L_k$, write $\CL=L_k\times_k C$ and $L=L_k\times_k K$.
    We use analogous notation for other groups and indexed families.

    \subsection{Tate--Shafarevich groups of finite groups}\label{sect_finite}

        We establish the vanishing of $\Sha^1_C(F)$ for finite commutative groups by Hilbert irreducibility.
        No constancy assumption on $F$ is required.

        \begin{theorem}\label{thm_finite_fini_sha}
            Let $C$ be a smooth, geometrically integral curve over a Hilbertian field $k$ with function field $K$, and let $F$ be a finite commutative algebraic group over $K$.
            Then $\Sha^1_C(F)$ is trivial.
        \end{theorem}

        \begin{proof}
            By Lemma \ref{lm_passage_smooth}, we may assume that $F$ is finite \'etale.
            The argument of \cite[Prop. 4.4]{HS22}, based on Hilbert irreducibility, applies over any Hilbertian field and gives the desired vanishing.
        \end{proof}

    \subsection{Tate--Shafarevich groups of multiplicative groups}\label{sect_multiplicative}

        We prove the finite generation of $\CK^1_C(\CM)$ for groups of multiplicative type.
        The argument combines calculations of Picard groups after finite separable base change with control of constant classes.

        \begin{theorem}\label{thm_mult_fini_sha}
            Let $M_k$ be an algebraic group of multiplicative type over $k$, and set $\CM:=M_k\times_k C$.
            Then $\CK^1_C(\CM)$ is finitely generated and $\Sha^1_C(M)$ is finite.
        \end{theorem}

        \begin{proof}
            Choose a finite Galois extension $l/k$ with Galois group $\Gamma$ such that \begin{equation*}
                M_l\simeq\Gm^d\times\prod_{i=1}^s\mu_{r_i}.
            \end{equation*}
            By Theorem \ref{thm_finite_fini_sha} and Lemma \ref{lm_compair_sha_ker_prop}, we have $\CK^1_{C_l}(\mu_{r_i})=0$ for every $i$.
            Since $\CK^1_{C_l}(\Gm)=\Pic(C_l)$, it follows that \begin{equation*}
                \CK^1_{C_l}(\CM)\simeq\Pic(C_l)^d.
            \end{equation*}
            The curve $C_l$ is normal and $l$ is finitely generated over its prime field, so $\Pic(C_l)$ is finitely generated by \cite[Coro. 2]{Kah06}.
            Thus $\CK^1_{C_l}(\CM)$ is finitely generated.

            To control the kernel of the restriction map, we consider the following diagram arising from the Hochschild--Serre spectral sequence \begin{equation*}\xymatrix{
                & H^1(\Gamma,M_l(C_l)/M_l(l)) \\
                0\ar[r] & H^1(\Gamma,M_l(C_l))\ar[r]\ar[u] & H^1(C,\CM)\ar[r] & H^1(C_l,\CM) \\
                & H^1(\Gamma,M_l(l))\ar[u]\ar@{^(->}[r]\ar[ur]^-{\varphi_\CM} & H^1(k,M_k).\ar[u]^-{\rho_\CM}
            }\end{equation*}
            Since $C_l$ is geometrically integral, $\mu_{r_i}(C_l)=\mu_{r_i}(l)$ for every $i$.
            Hence \begin{equation*}
                M_l(C_l)/M_l(l)\simeq \bigl(\Gamma(C_l,\CO_{C_l})^\times/l^\times\bigr)^d
            \end{equation*} is a finitely generated free abelian group by Rosenlicht's lemma.
            Consequently, $H^1(\Gamma,M_l(C_l)/M_l(l))$ is finite.
            The diagram therefore shows that the kernel of $H^1(C,\CM)\to H^1(C_l,\CM)$ modulo $\im(\varphi_\CM)$ is finite.

            As in the proof of Lemma \ref{lm_constant_fini}, the intersection $\im(\rho_\CM)\cap\CK^1_C(\CM)$ is contained in the image of $\Sha^1_\Sigma(k,M_k)$ for some finite set of places $\Sigma$.
            We claim that this classical Tate--Shafarevich group is finite.
            The proof is similar to that of Corollary \ref{coro_classical_sha_fini}.
            Let $M_k^{\mathrm{sm}}$ be the maximal smooth subgroup of $M_k$.
            By \cite[Ex. C.4.3]{CGP15}, there is an isomorphism \begin{equation*}
                \Sha^1_\Sigma(k,M_k^\sm)\simeq \Sha^1_\Sigma(k,M_k).
            \end{equation*}
            Write $M_k^\sm$ as an extension of a finite \'etale group $F_k$ of order prime to $p$ by its maximal torus $T_k$.
            By Lemma \ref{lm_sha_exact_constant}(ii), there is a finite set of places $\Sigma_0\supseteq\Sigma$ for which the sequence \begin{equation*}
                \Sha^1_{\Sigma_0}(k,T_k)\lra \Sha^1_{\Sigma_0}(k,M_k^\sm)\lra \Sha^1_{\Sigma_0}(k,F_k)
            \end{equation*} is exact.
            The group $\Sha^1_{\Sigma_0}(k,T_k)$ is finite by the exact sequence \begin{equation*}
                0\lra\Sha^1(k,T_k)\lra \Sha^1_{\Sigma_0}(k,T_k)\lra \prod_{v\in\Sigma_0}H^1(\hat k_v,T_k),
            \end{equation*} where the first group is finite by \cite[IV, \S2.6(a)]{Oes84}, and the last group is finite by \cite[Thm. 5.12.24(a)]{Poo17}.
            Moreover, $\Sha^1_{\Sigma_0}(k,F_k)$ is finite by Corollary \ref{coro_classical_sha_fini}, since it is killed by the order of $F_k$, which is prime to $p$.
            Thus $\Sha^1_{\Sigma_0}(k,M_k^\sm)$ is finite, and so is its subgroup $\Sha^1_\Sigma(k,M_k^\sm)$.
            This proves the claim.

            The claim, the diagram above, and the inclusion $\im(\varphi_\CM)\subseteq\im(\rho_\CM)$ show that the restriction map \begin{equation*}
                \CK^1_C(\CM)\lra\CK^1_{C_l}(\CM)
            \end{equation*} has finite kernel.
            Since the target is finitely generated, $\CK^1_C(\CM)$ is finitely generated as well.
            By Lemma \ref{lm_compair_sha_ker_sm}, $\Sha^1_C(M)$ is a quotient of $\CK^1_C(\CM)$, so it is finitely generated and, being torsion, finite.
        \end{proof}

%% file: sect_obstruction.tex
\section{Obstructions to exactness in sequences of Tate--Shafarevich groups}\label{sect_obstruction_exact}

    We study the obstruction to exactness in the integral Tate--Shafarevich groups associated with an extension of commutative algebraic groups.
    We give a criterion for its finite generation and examine how it changes when the structure group is decomposed into an extension.
    These results will be used for finite subgroup schemes of abelian varieties and for the torus part of a semi-abelian variety.
    For a pair $(C,G_k)$, condition $(\dagger)$ is defined in Definition \ref{def_condition_dagger}.

    \vspace{0.5em}
    We first construct the obstruction group associated with an extension.
    Let $0\to \CN\to \CG\stackrel{\pi}{\to} \CH\to 0$ be an exact sequence of commutative constant group schemes over $C$.
    The cohomology sequences over $C$ and its completed local rings give the following commutative diagram with exact rows and columns \begin{equation*}\xymatrix{
        & & \CK^1_C(\CN)\ar[r]\ar[d] & \ker(\CK^1_C(\CG)\to\CK^1_C(\CH))\ar[d] \\
        0\ar[r] & \CH(C)/\pi(\CG(C))\ar[r]^-\delta\ar[d]^-{\alpha^\flat_{C,\pi}} & H^1(C,\CN)\ar[r]\ar[d]^-{\vartheta_{C,\CN}} & H^1(C,\CN)/\delta(\CH(C))\ar[r]\ar[d]^-{\beta^\flat_{C,\pi}} & 0 \\
        0\ar[r] & \prod\limits_{c\in C^{(1)}}\CH(\hat \CO_c)/\pi(\CG(\hat \CO_c))\ar[r]^-\delta\ar[d] & \prod\limits_{c\in C^{(1)}}H^1(\hat \CO_c,\CN)\ar[r]\ar[d] & \prod\limits_{c\in C^{(1)}}H^1(\hat \CO_c,\CN)/\delta(\CH(\hat \CO_c))\ar[r] & 0 \\
        & \cok(\alpha^\flat_{C,\pi})\ar[r]^-{\gamma^\flat_{C,\pi}} & \cok(\vartheta_{C,\CN}).
    }\end{equation*}
    The snake lemma gives the following commutative diagram with exact row and column \begin{equation}\label{eq_ker_gamma_integral}\begin{aligned}\xymatrix{
        \CK^1_C(\CN)\ar[d] \\
        \ker(\beta^\flat_{C,\pi})\ar@{^(->}[r]\ar@{->>}[d]^-{\varepsilon^\flat_{C,\pi}} & \CK^1_C(\CG)\ar[r]^-{\eta^\flat_{C,\pi}} & \CK^1_C(\CH) \\
        \ker(\gamma^\flat_{C,\pi})
    }\end{aligned}\end{equation} with exact row and column.
    We identify $\ker(\beta^\flat_{C,\pi})$ with its image in $\CK^1_C(\CG)$ under the displayed injection.
    Base change to $\bar k$ and the cohomology sequence give the natural homomorphisms \begin{equation}\label{eq_integral_geometric_comparison}\xymatrix{
        H^1(\bar C,\CN) & H^1(C,\CN)\ar[l]_-{\tilde b_\CN}\ar[r]^-{\iota_*} & H^1(C,\CG)\ar[r] & H^1(C,\CH).
    }\end{equation}
    Put \begin{equation}\label{eq_integral_admissible_twists}
        \sP_\pi:=\iota_*^{-1}(\CK^1_C(\CG))\subseteq H^1(C,\CN).
    \end{equation}
    Thus $\sP_\pi$ consists of the classes of $\CN$-torsors whose pushouts to $\CG$ are locally trivial.

    \begin{lemma}\label{lm_sha_exact_integral}
        Suppose that $C$ is proper and the pair $(C,G_k)$ satisfies $(\dagger)$.
        Assume that $\tilde b_\CN(\sP_\pi)$ is finitely generated.
        Then $\ker(\gamma^\flat_{C,\pi})$ is finitely generated.
        Moreover, the finite generation of $\CK^1_{C}(\CN)$ and $\CK^1_{C}(\CH)$ implies the finite generation of $\CK^1_C(\CG)$.
    \end{lemma}

    \begin{proof}
        Consider the descent set associated with the $\CN$-torsor $\pi:\CG\to\CH$ \begin{equation*}
            \CH(\prod_{c\in C^{(1)}}\hat \CO_c)^\pi:=\{\{P_c\}\in \CH(\prod_{c\in C^{(1)}}\hat \CO_c):([\CG_{P_c}])_c\in\im(\vartheta_{C,\CN})\},
        \end{equation*} where $\CG_{P_c}$ is the fibre of $\pi$ at $P_c$, and $\vartheta_{C,\CN}$ is the product of the restriction maps to the completed local rings.
        In terms of twists, this set can be written as \begin{equation*}
            \CH(\prod_{c\in C^{(1)}}\hat \CO_c)^\pi=\bigcup\limits_{\sigma\in H^1(C,\CN)}\pi^\sigma(\CG^\sigma(\prod_{c\in C^{(1)}}\hat \CO_c)).
        \end{equation*}
        The obstruction group is therefore \begin{equation*}
            \ker(\gamma^\flat_{C,\pi})=\frac{\CH(\prod_{c\in C^{(1)}}\hat \CO_c)^\pi}{\CH(C)}/\im(\pi).
        \end{equation*}
        Fix $\sigma\in\sP_\pi$ and choose a tuple $\{P_c\}$ in the image of $\CG^\sigma(\prod_{c\in C^{(1)}}\hat\CO_c)$ under $\pi^\sigma$.
        Translation by the chosen tuple gives \begin{equation}\label{eq_twist_torsor_integral}
            \pi^\sigma(\CG^\sigma(\prod_{c\in C^{(1)}}\hat \CO_c))=\pi(\CG(\prod_{c\in C^{(1)}}\hat \CO_c))+\{P_c\}.
        \end{equation}
        
        By \eqref{eq_integral_geometric_comparison} and \eqref{eq_ker_gamma_integral}, the restriction of $\iota_*$ maps $\sP_\pi$ onto $\ker(\beta^\flat_{C,\pi})$, and $\varepsilon^\flat_{C,\pi}$ maps the latter group onto $\ker(\gamma^\flat_{C,\pi})$.
        Choose classes in $\sP_\pi$ whose restrictions generate $\tilde b_\CN(\sP_\pi)$.
        Subtracting a suitable integral linear combination of these classes from any $\sigma\in\sP_\pi$ gives a class in $\sP_\pi\cap\ker(\tilde b_\CN)$.
        It therefore suffices to show that the image of $\sP_\pi\cap\ker(\tilde b_\CN)$ in $\ker(\gamma^\flat_{C,\pi})$ is finitely generated.

        Write $\rho_\CN:H^1(k,N_k)\to H^1(C,\CN)$ for the homomorphism analogous to $\rho_\CG$ in \eqref{eq_leray_ss_K}.
        By \eqref{eq_leray_ss_K} for $N_k$, the quotient $\ker(\tilde b_\CN)/\im(\rho_\CN)$ embeds into $H^1(k,f_*f^*N_k/N_k)$, which is finite by Lemma \ref{lm_global_function_constant}.
        Thus $\sP_\pi\cap\im(\rho_\CN)$ has finite index in $\sP_\pi\cap\ker(\tilde b_\CN)$.
        Its image under $\iota_*$ lies in $\im(\rho_\CG)\cap\CK^1_C(\CG)$, which is finite by Lemma \ref{lm_constant_fini}.
        The image of $\sP_\pi\cap\ker(\tilde b_\CN)$ under $\varepsilon^\flat_{C,\pi}\circ\iota_*$ is therefore finite, so $\ker(\gamma^\flat_{C,\pi})$ is finitely generated.
        The final assertion follows from \eqref{eq_ker_gamma_integral}.
    \end{proof}

    We next examine how the obstruction $\ker(\gamma^\flat_{C,\pi})$ defined in \eqref{eq_ker_gamma_integral} changes when the kernel $N_k$ is itself an extension.

    \begin{lemma}\label{lm_exact_desc_set}
        Suppose that there is a commutative diagram of commutative algebraic groups over $k$ with exact row and column \begin{equation}\label{eq_exact_gamma_sub_quo}\begin{aligned}\xymatrix{
            & 0\ar[d] \\
            & S_k\ar[d]\ar@{^(->}[dr] \\
            0\ar[r] & N_k\ar[r]\ar[d]^-q & G_k\ar[r]^-\pi\ar@{->>}[dr]_-{\pi_1} & H_k\ar[r] & 0 \\
            & P_k\ar[d] & & M_k\ar@{->>}[u]_-{\pi_2} \\
            & \ 0.
        }\end{aligned}\end{equation}
        There are natural homomorphisms \begin{equation}\label{eq_exact_desc_set}
            \ker(\gamma^\flat_{C,\pi_1})\lra\ker(\gamma^\flat_{C,\pi})\lra\ker(\gamma^\flat_{C,\pi_2}).
        \end{equation}
        The following assertions hold.
        \begin{enumerate}[(i)]
            \item If $\cok(\eta^\flat_{C,q})=0$, then \eqref{eq_exact_desc_set} is exact.
            \item If $\cok(\eta^\flat_{C,q})$ is finitely generated, then the finite generation of $\ker(\gamma^\flat_{C,\pi_1})$ and $\ker(\gamma^\flat_{C,\pi_2})$ implies the finite generation of $\ker(\gamma^\flat_{C,\pi})$.
        \end{enumerate}
    \end{lemma}

    \begin{proof}
        Functoriality of \eqref{eq_ker_gamma_integral} gives a commutative diagram with exact columns \begin{equation*}\xymatrix{
            \CK^1_C(\CS)\ar[r]\ar[d] & \CK^1_C(\CN)\ar[r]^-{\eta^\flat_{C,q}}\ar[d] & \CK^1_C(\CP)\ar[d] \\
            \ker(\beta^\flat_{C,\pi_1})\ar@{^(->}[r]\ar@{->>}[d]^-{\varepsilon^\flat_{C,\pi_1}} & \ker(\beta^\flat_{C,\pi})\ar[r]^-{\pi_{1,*}}\ar@{->>}[d]^-{\varepsilon^\flat_{C,\pi}} & \ker(\beta^\flat_{C,\pi_2})\ar@{->>}[d]^-{\varepsilon^\flat_{C,\pi_2}} \\
            \ker(\gamma^\flat_{C,\pi_1})\ar[r] & \ker(\gamma^\flat_{C,\pi})\ar[r] & \ker(\gamma^\flat_{C,\pi_2}).
        }\end{equation*}
        Under the identifications in \eqref{eq_ker_gamma_integral}, the middle row is exact since $\pi=\pi_2\circ\pi_1$ ensures that every class in $\CK^1_C(\CG)$ that maps to zero in $\CK^1_C(\CM)$ also maps to zero in $\CK^1_C(\CH)$.
        By exactness of the columns, the bottom row is obtained from the middle row by quotienting by the images of the top row and therefore has zero composite.

        To determine the defect of exactness, consider the commutative diagram with exact rows \begin{equation*}\xymatrix{
            0\ar[r] & \ker(\varepsilon^\flat_{C,\pi})\ar[r]\ar[d]^-{\pi_{1,*}} & \ker(\beta^\flat_{C,\pi})\ar[r]^-{\varepsilon^\flat_{C,\pi}}\ar[d]^-{\pi_{1,*}} & \ker(\gamma^\flat_{C,\pi})\ar[r]\ar[d] & 0 \\
            0\ar[r] & \ker(\varepsilon^\flat_{C,\pi_2})\ar[r] & \ker(\beta^\flat_{C,\pi_2})\ar[r]^-{\varepsilon^\flat_{C,\pi_2}} & \ker(\gamma^\flat_{C,\pi_2})\ar[r] & 0.
        }\end{equation*}
        Define \begin{equation*}
            \sJ_\pi:=\frac{\pi_{1,*}(\ker(\beta^\flat_{C,\pi}))\cap\ker(\varepsilon^\flat_{C,\pi_2})}{\pi_{1,*}(\ker(\varepsilon^\flat_{C,\pi}))}.
        \end{equation*}
        The denominator is contained in the numerator by commutativity.
        Since the kernel of the middle vertical map is $\ker(\beta^\flat_{C,\pi_1})$, the snake lemma gives an exact sequence \begin{equation*}
            \ker(\beta^\flat_{C,\pi_1})\lra\ker(\ker(\gamma^\flat_{C,\pi})\to\ker(\gamma^\flat_{C,\pi_2}))\lra\sJ_\pi\lra0.
        \end{equation*}
        By the first diagram, the first homomorphism in this sequence factors through $\varepsilon^\flat_{C,\pi_1}$, giving an exact sequence \begin{equation}\label{eq_composition_gamma_defect}
            \ker(\gamma^\flat_{C,\pi_1})\lra\ker(\ker(\gamma^\flat_{C,\pi})\to\ker(\gamma^\flat_{C,\pi_2}))\lra\sJ_\pi\lra0.
        \end{equation}
        By \eqref{eq_ker_gamma_integral}, $\ker(\varepsilon^\flat_{C,\pi_2})$ is the image of $\CK^1_C(\CP)$ in $\CK^1_C(\CM)$, whereas $\pi_{1,*}(\ker(\varepsilon^\flat_{C,\pi}))$ is the image of $\CK^1_C(\CN)$ in $\CK^1_C(\CM)$.
        Hence there is a natural surjection \begin{equation*}
            \cok(\eta^\flat_{C,q})\relbar\joinrel\surj\ker(\varepsilon^\flat_{C,\pi_2})/\pi_{1,*}(\ker(\varepsilon^\flat_{C,\pi})).
        \end{equation*}
        Since $\sJ_\pi$ is a subgroup of the target, it is zero if $\cok(\eta^\flat_{C,q})$ is zero and finitely generated if $\cok(\eta^\flat_{C,q})$ is finitely generated.
        Both assertions now follow from \eqref{eq_composition_gamma_defect}.
    \end{proof}

%% file: sect_semi_abelian.tex
\section{Semi-abelian varieties}\label{sect_semi_abelian_varieties}

    In this section, we prove the finiteness of Tate--Shafarevich groups for constant semi-abelian varieties under suitable hypotheses on the curve and the abelian quotient.
    We first treat the abelian case.
    This extends the prime-to-$p$ finiteness established by Sa\"{i}di and Tamagawa in \cite[Thm. 4.1]{ST20} and gives an alternative proof in the cases covered by both results.

    Our approach includes the prime $p$ both in the vanishing of Tate modules and in the finiteness results at each torsion level.
    Following Sa\"{i}di and Tamagawa, we use Selmer groups to compare these Tate modules with geometric cohomology.
    Raynaud's description of this cohomology in terms of the Picard functor extends the comparison to $p$-power torsion and allows us to prove the vanishing for every prime.
    At finite torsion levels, the connected unipotent part of the torsion subgroup schemes requires a different argument.
    We use the obstruction groups introduced in Section \ref{sect_obstruction_exact}, together with a more detailed reduction for $\alpha_p$-torsors, to establish finiteness also for the $p$-primary torsion.
    We combine these results with a finite coefficient version of the Tate conjecture to prove Theorem \ref{thm_ab_fini_sha}.
    In the final subsection, we use the abelian case together with the results for tori from Section \ref{sect_multiplicative} to treat semi-abelian varieties.

    For an abelian variety $A_k$ over $k$, write $\CA=A_k\times_k C$ and $A=A_k\times_k K$.
    We use analogous notation for other groups and indexed families.

    \subsection{Selmer groups and Tate modules}
    
        We begin by recalling the Selmer groups attached to $A$.
        These groups provide a natural framework for relating the $n$-torsion in $\Sha^1_C(A)$ to the cohomology of the finite subgroup schemes $A[n]$.
    
        For each positive integer $n$, consider the following commutative diagram with exact rows \begin{equation*}\xymatrix{
            0\ar[r] & A(K)/n\ar[r]\ar[d] & H^1(K,A[n])\ar[r]\ar[d]^{\theta_{C,A[n]}} & H^1(K,A)[n]\ar[r]\ar[d] & 0 \\
            0\ar[r] & \prod\limits_{c\in C^{(1)}}A(\hat K_c)/n\ar[r] & \prod\limits_{c\in C^{(1)}}H^1(\hat K_c,A[n])\ar[r] & \prod\limits_{c\in C^{(1)}}H^1(\hat K_c,A)[n]\ar[r] & 0.
        }\end{equation*}
        Define the $n$-Selmer group $\Sel_n(A)$ to consist of the elements of $H^1(K,A[n])$ whose image under $\theta_{C,A[n]}$ comes from $\prod_{c\in C^{(1)}}A(\hat K_c)/n$; this group is isomorphic to the kernel of $H^1(K,A[n])\to \prod_{c\in C^{(1)}}H^1(\hat K_c,A)$ and is the middle term of the pullback of the upper row along $\Sha^1_C(A)[n]\hookrightarrow H^1(K,A)[n]$.
        We have a natural commutative diagram with exact rows \begin{equation*}\xymatrix{
            0\ar[r] & H^1(C,\CA[n])\ar[r]\ar[d]^{\vartheta_{C,\CA[n]}} & H^1(K,A[n])\ar[r]\ar[d]^{\theta_{C,A[n]}} & \bigoplus\limits_{c\in C^{(1)}}H^2_c(C,\CA[n])\ar@{^(->}[d] \\
            0\ar[r] & \prod\limits_{c\in C^{(1)}}H^1(\hat \CO_c,\CA[n])\ar[r] & \prod\limits_{c\in C^{(1)}}H^1(\hat K_c,A[n])\ar[r] & \prod\limits_{c\in C^{(1)}}H^2_c(\hat \CO_c,\CA[n]).
        }\end{equation*}
        By \cite[Lem. 2.9]{DH19}, the excision isomorphism for fppf cohomology identifies $H^2_c(C,\CA[n])$ with $H^2_c(\CO_c,\CA[n])$.
        By \cite[Lem. 2.6]{DH19}, $H^2_c(\CO_c,\CA[n])\to H^2_c(\hat \CO_c,\CA[n])$ is an isomorphism as well.
        Thus the last vertical map in the diagram is injective.
        Consequently, we may also identify $\Sel_n(A)$ with the subgroup of $H^1(C,\CA[n])$ consisting of the classes whose image under $\vartheta_{C,\CA[n]}$ comes from $\prod_{c\in C^{(1)}}\CA(\hat \CO_c)/n$.
    
        Let $\ell$ be a prime and $r$ a positive integer.
        The definition of the Selmer group gives a short exact sequence \begin{equation*}
            0\lra A(K)/\ell^r \lra \Sel_{\ell^r}(A)\lra \Sha^1_C(A)[\ell^r]\lra 0.
        \end{equation*}
        These sequences are compatible with the natural projections on the left and the maps induced by multiplication by $\ell$ on the middle and right terms.
        Since the transition maps $A(K)/\ell^{r+1}\to A(K)/\ell^r$ are surjective, this inverse system satisfies the Mittag--Leffler condition.
        Taking inverse limits therefore yields a short exact sequence \begin{equation*}
            0\lra A(K)^{\wedge,\ell}\lra \Sel^{(\ell)}(A)\lra T_\ell\Sha^1_C(A)\lra 0,
        \end{equation*} where $A(K)^{\wedge,\ell}$ is the $\ell$-adic completion of $A(K)$, and $\Sel^{(\ell)}(A)$ is the inverse limit of $\Sel_{\ell^r}(A)$.
        Using this integral description, restriction to $\bar C$ and passage to inverse limits give \begin{equation*}
            \psi:\Sel^{(\ell)}(A)\lra \plim\nolimits_r H^1(\bar C,\CA[\ell^r])^{\bar k/k}.
        \end{equation*}
        The preceding short exact sequence then induces a homomorphism \begin{equation}\label{eq_Tate_comparison}
            \varphi:T_\ell\Sha^1_C(A)\lra \plim\nolimits_r H^1(\bar C,\CA[\ell^r])^{\bar k/k}/A(K)^{\wedge,\ell},
        \end{equation} where the denominator denotes the image of $A(K)^{\wedge,\ell}$ under $\psi$.
    
        \begin{lemma}\label{lm_Tate_comparison_injective}
            Suppose that $C$ is proper and $C(k)\neq\emptyset$.
            Then the homomorphism $\varphi$ in (\ref{eq_Tate_comparison}) is injective.
        \end{lemma}
    
        \begin{proof}
            By the proof of Lemma \ref{lm_global_function_constant}(ii), we have $f_*f^*A_k[\ell^r]=A_k[\ell^r]$.
            The Leray spectral sequence therefore yields the following exact sequence \begin{equation*}
                0\lra H^1(k,A_k[\ell^r])\lra H^1(C,\CA[\ell^r])\lra H^1(\bar C,\CA[\ell^r])^{\bar k/k}.
            \end{equation*}
            We claim that \begin{equation}\label{eq_claim_ker_zero}
                \Sel_{\ell^r}(A)\cap H^1(k,A_k[\ell^r])=A_k(k)/\ell^r,
            \end{equation} where the group on the right is viewed as a subgroup of $H^1(k,A_k[\ell^r])$ via the Kummer map.
            One inclusion is immediate.
            For the reverse inclusion, fix $c\in C(k)$.
            The composite \begin{equation*}
                H^1(k,A_k[\ell^r])\lra H^1(C,\CA[\ell^r]) \lra H^1(k(c),A_k[\ell^r])
            \end{equation*} is the identity.
            By the local Selmer condition, the specialisation at $c$ of any element of $\Sel_{\ell^r}(A)$ lies in the Kummer image of $A_k(k)/\ell^r$.
            This proves (\ref{eq_claim_ker_zero}).
    
            Left exactness of inverse limits therefore gives \begin{equation*}
                \ker(\psi)=\plim\nolimits_r \Sel_{\ell^r}(A)\cap H^1(k,A_k[\ell^r])=\plim\nolimits_r A_k(k)/\ell^r \subseteq A(K)^{\wedge,\ell}.
            \end{equation*}
            Hence the induced homomorphism $\varphi$ is injective.
        \end{proof}
        
        \begin{lemma}\label{lm_Tate_mod_zero}
            Suppose that $C$ is proper and $C(k)\neq\emptyset$.
            Then $T_\ell\Sha^1_C(A)=0$ for every prime $\ell$.
        \end{lemma}
    
        \begin{proof}
            By Lemma \ref{lm_Tate_comparison_injective}, it suffices to prove the surjectivity of $A(K)^{\wedge,\ell}\to \plim\nolimits_r H^1(\bar C,\CA[\ell^r])^{\bar k/k}$.
    
            The Leray spectral sequence gives the following exact sequence \begin{equation*}
                0\lra H^1(k,A_k[\ell^r])\lra H^1(C,\CA[\ell^r])\lra H^0(k,R^1f_*\CA[\ell^r])\stackrel{d_2}{\lra} H^2(k,A_k[\ell^r])\stackrel{f^*}{\lra} H^2(C,\CA[\ell^r]).
            \end{equation*}
            Since $C(k)\neq\emptyset$, the map $f^*$ is injective.
            We obtain a short exact sequence \begin{equation}\label{eq_short_spectral_sequence}
                0\lra H^1(k,A_k[\ell^r])\lra H^1(C,\CA[\ell^r])\lra H^0(k,R^1f_*\CA[\ell^r])\lra 0.
            \end{equation}
            Note that \begin{equation*}
                H^1(\bar C,\CA[\ell^r])^{\bar k/k}:=\im(H^1(C,\CA[\ell^r])\to H^1(\bar C,\CA[\ell^r])).
            \end{equation*}
            Under the natural inclusion $H^0(k,R^1f_*\CA[\ell^r])\hookrightarrow H^1(\bar C,\CA[\ell^r])$, the surjection in \eqref{eq_short_spectral_sequence} is identified with the geometric restriction map.
            Hence we obtain a natural identification \begin{equation*}
                H^1(\bar C,\CA[\ell^r])^{\bar k/k}\simeq H^0(k,R^1f_*\CA[\ell^r]).
            \end{equation*}
            Let $J_k$ be the Jacobian of $C$.
            Fix $c_0\in C(k)$, and let $\alpha:C\to J_k$ be the corresponding Albanese morphism.
            We identify $J_k^\vee$ with $\BPic^0_{C/k}$ via $\alpha^*$.
            Then we obtain \begin{equation*}
                H^0(k,R^1f_*\CA[\ell^r])\simeq \Hom_k(A_k^\vee[\ell^r],\BPic_{C/k})\simeq \Hom_k(A_k^\vee[\ell^r],J_k^\vee[\ell^r])\simeq \Hom_k(J_k[\ell^r],A_k[\ell^r]),
            \end{equation*} where the first isomorphism is given by \cite[Prop. 6.2.1]{Ray70}, the second follows because every homomorphism from $A_k^\vee[\ell^r]$ has image in $\BPic_{C/k}[\ell^r]\simeq J_k^\vee[\ell^r]$, and the third follows from Cartier duality and the perfect Weil pairings.
            Since the preceding isomorphisms are compatible with the multiplication-by-$\ell$ maps $A_k[\ell^{r+1}]\to A_k[\ell^r]$, passing to inverse limits gives \begin{equation*}
                \plim\nolimits_r H^1(\bar C,\CA[\ell^r])^{\bar k/k}\simeq \plim\nolimits_r \Hom_k(J_k[\ell^r],A_k[\ell^r]).
            \end{equation*}
            
            Since $C(k)\neq\emptyset$, the natural map $A(K)\to\Hom_k(J_k,A_k)$ induced by the Albanese property of $J_k$ is surjective.
            As $\Hom_k(J_k,A_k)$ is a finitely generated free abelian group, this induces a surjection \begin{equation}\label{eq_alb_surj}
                A(K)^{\wedge,\ell}\relbar\joinrel\twoheadrightarrow \Hom_k(J_k,A_k)\otimes_\BZ\BZ_\ell.
            \end{equation}
            When $\ell\neq p$, the results of \cite{Zar76,MB85} give \begin{equation*}
                \Hom_k(J_k,A_k)\otimes_\BZ\BZ_\ell\simeq \Hom_{\Gamma_k}(T_\ell J_k,T_\ell A_k).
            \end{equation*}
            When $\ell= p$, \cite[Thm. 2.6]{dJ98} gives \begin{equation*}
                \Hom_k(J_k,A_k)\otimes_\BZ\BZ_p\simeq \Hom_k(J_k\{p\},A_k\{p\}).
            \end{equation*}
            Thus the target in (\ref{eq_alb_surj}) is isomorphic to $\plim\nolimits_r \Hom_k(J_k[\ell^r],A_k[\ell^r])$ in both cases.
            We therefore obtain the following diagram \begin{equation*}\xymatrix{
                A(K)^{\wedge,\ell}\ar[r]^-{\psi|_{A(K)^{\wedge,\ell}}}\ar@{->>}[d] & \plim\nolimits_r H^1(\bar C,\CA[\ell^r])^{\bar k/k}\ar[d]^-\simeq \\
                \Hom_k(J_k,A_k)\otimes_\BZ\BZ_\ell\ar[r]^-\simeq & \plim\nolimits_r \Hom_k(J_k[\ell^r],A_k[\ell^r]).
            }\end{equation*}
            To prove that $\psi|_{A(K)^{\wedge,\ell}}$ is surjective, it suffices to check that this diagram commutes.
    
            For $P\in A(K)$, viewed as a morphism $C\to A_k$, write $P=P(c_0)+u_P\circ \alpha$ uniquely, where $u_P$ lies in $\Hom_k(J_k,A_k)$.
            At level $\ell^r$, the composite of the left vertical and bottom horizontal maps sends the class of $P$ to $u_P|_{J_k[\ell^r]}$.
            On the other hand, let $E$ denote the torsor $\times\ell^r:A_k\to A_k$. 
            The upper horizontal map sends the class of $P$ to its geometric Kummer class, represented by the geometric restriction of the $A_k[\ell^r]$-torsor \begin{equation*}
                T_P:=C\times_{P,A_k,\times\ell^r}A_k\lra C,
            \end{equation*} which is the pullback of $E$ along $P$.
            Since the constant term $P(c_0)$ is divisible by $\ell^r$ over $\bar k$, its geometric Kummer class is trivial.
            Set $Q=u_P\circ \alpha$.
            Thus $P$ and $Q$ have the same geometric Kummer class.
            Recall that Raynaud's map (cf. \cite[Prop. 6.2.1]{Ray70}) associates to an $A_k[\ell^r]$-torsor $T\to C$ the homomorphism \begin{equation*}
                \rho_T:(A_k[\ell^r])^D\longrightarrow\BPic_{C/k},\quad (\chi:A_k[\ell^r]_S\to\mathbb G_{m,S})\mapsto [\CL_{T_S,\chi}],
            \end{equation*} where $S$ is a $k$-scheme, and the line bundle $\CL_{T_S,\chi}$ corresponds to the $\mathbb G_m$-torsor $T_S\times^{A_k[\ell^r]_S}_S\mathbb G_{m,S}$ obtained by pushing out $T_S$ along $\chi$.
            Since the contracted product commutes with pullback, we have \begin{equation*}
                \CL_{(T_Q)_S,\chi}\simeq Q_S^*\CL_{E_S,\chi}=\alpha_S^*u_{P,S}^*\CL_{E_S,\chi}.
            \end{equation*}
            Under the Cartier duality identification $(A_k[\ell^r])^D\simeq A_k^\vee[\ell^r]$, the homomorphism $\rho_E$ is the natural inclusion $A_k^\vee[\ell^r]\hookrightarrow A_k^\vee=\BPic^0_{A_k/k}$.
            Consequently, Raynaud's map sends the class of $T_Q$ to the composite \begin{equation*}
                A_k^\vee[\ell^r]\xrightarrow{u_P^\vee[\ell^r]} J_k^\vee[\ell^r] \xrightarrow{\alpha^*}\BPic_{C/k}.
            \end{equation*}
            At level $\ell^r$, the right vertical map therefore sends the geometric Kummer class of $P$ to $u_P[\ell^r]$, using the identification $\alpha^*:J_k^\vee=\BPic^0_{J_k/k}\simeq\BPic^0_{C/k}$ and Cartier duality.
            The diagram therefore commutes at each finite level and hence after passage to inverse limits, as required.
        \end{proof}
    
        \begin{remark}
            The construction of $\varphi$ is inspired by the proof of \cite[Thm. 4.1]{ST20}, where Sa\"{\i}di and Tamagawa treat the case $\ell\neq p$.
            Using the isomorphisms \begin{equation*}
                \Hom_k(J_k,A_k)\otimes_\BZ\BZ_\ell \simeq \Hom_{\Gamma_k}(T_\ell J_k,T_\ell A_k) \simeq \Hom_{\cts}(\pi_1^\et(\bar C)^{\ab,\ell},T_\ell A_k)^{\Gamma_k} \simeq \plim\nolimits_r H^1(\bar C,\CA[\ell^r])^{\Gamma_k},
            \end{equation*} they show that the natural map from $A(K)^{\wedge,\ell}$ to the last group is surjective, and hence $T_\ell\Sha^1_C(A)=0$.
            Under the hypotheses of Lemma \ref{lm_Tate_mod_zero}, our argument extends the vanishing to $\ell=p$ and gives an alternative proof for $\ell\neq p$.
        \end{remark}

    \subsection{Finiteness at torsion level}
    
        We now turn to finite-level torsion, beginning with the more delicate case of $p$-power torsion.
        We first establish the following injectivity result for the specialisation of $\alpha_p$-torsors.
    
        \begin{lemma}\label{lm_special_inj}
            The specialisation map \begin{equation*}
                \rho:H^1(C,\alpha_p)\lra \prod\limits_{\substack{c\in C^{(1)} \\ k(c)/k\text{ separable}}}H^1(k(c),\alpha_p)
            \end{equation*} is injective.
        \end{lemma}
    
        \begin{proof}
            Let $\sigma\in H^1(C,\alpha_p)$ be a non-zero class.
            On some non-empty affine open $U\subseteq C$, the class is represented by an equation $T^p=h$, where $h\in\CO_C(U)$.
            Moreover, $h\notin K^p$ because $\sigma$ is not generically trivial.
            For any closed point $c\in U$, the specialised class is represented by $T^p=h(c)$.
            We shall show that there is a closed point $c$ such that $k(c)/k$ is separable and $h(c)\notin k(c)^p$.
            
            Denote by $\drv_{K/k}$ the universal derivation relative to $k$.
            If $\drv_{K/k}(h)\neq 0$, we may shrink $U$ so that $h$ defines a finite \'etale cover of a dense open $V$ of the affine line.
            Choose $v\in V(k)$ with $v\notin k^p$ and a closed point $c$ above $v$.
            Then $k(c)/k$ is separable and $h(c)=v$ cannot become a $p$th power in $k(c)$.
            
            If $\drv_{K/k}(h)=0$, we use the fact that $k$ has transcendence degree one over $\mathbb F_p$ and therefore admits a $p$-basis consisting of a single element $t$.
            Since $\ker(\drv_{K/k})=k\cdot K^p$, we can write \begin{equation*}
                h=g_0^p+tg_1^p+\cdots+t^{p-1}g_{p-1}^p, \quad g_i\in K.
            \end{equation*}
            Since $h\notin K^p$, at least one $g_j$ with $j>0$ is non-zero.
            Shrink $U$ so that all $g_i$ are regular and $g_j$ is nowhere vanishing, and choose a closed point $c\in U$ such that $k(c)/k$ is separable.
            Thus $1,t,\cdots,t^{p-1}$ remain linearly independent over $k(c)^p$.
            Since $g_j(c)\neq 0$, it follows that $h(c)\notin k(c)^p$.
        \end{proof}
    
        Recall the integral obstruction group $\ker(\gamma^\flat_{C,\pi})$ introduced in \eqref{eq_ker_gamma_integral}, which governs the reduction of the finite generation of $\CK^1_C(\CG)$ to the corresponding questions for the kernel and quotient in an exact sequence.
        The results of Section \ref{sect_obstruction_exact} cover most of the cases needed in the proof of the main theorem, with the exception of $\alpha_p$-torsors.
        The injectivity of the specialisation map allows us to control the relevant obstruction groups using finitely many closed points of $C$.
        This yields the following finiteness result for $\alpha_p$-torsors, which will allow us to establish the finiteness of $\Sha^1_C(A)[p^r]$.
        
        \begin{proposition}\label{prop_ab_alpha_p_torsor}
            Let $0\to \alpha_p\to G\stackrel{\pi}{\to} H\to 0$ be an exact sequence of constant commutative algebraic groups over $K$.
            Suppose that $C$ is proper and $H_k(k(c))$ is finitely generated for every closed point $c$ of $C$.
            Then $\ker(\gamma^\flat_{C,\pi})$ is finite.
        \end{proposition}
    
        \begin{proof}
            As in the proof of Lemma \ref{lm_sha_exact_integral}, we have \begin{equation*}
                \ker(\gamma^\flat_{C,\pi})=\frac{\bigcup_{\sigma\in H^1(C,\alpha_p)}\pi^\sigma(\CG^\sigma(\prod_{c\in C^{(1)}}\hat \CO_c))}{\CH(C)}/\im(\pi).
            \end{equation*}
            For each $\sigma\in H^1(C,\alpha_p)$ for which the corresponding term is non-empty, choose $\{P_c\}\in\pi^\sigma(\CG^\sigma(\prod_{c\in C^{(1)}}\hat \CO_c))$.
            Then \begin{equation}\label{eq_twist_alpha_torsor}
                \pi^\sigma(\CG^\sigma(\prod_{c\in C^{(1)}}\hat \CO_c))=\pi(\CG(\prod_{c\in C^{(1)}}\hat \CO_c))+\{P_c\}.
            \end{equation}
            Thus each non-empty term in the union has a singleton image in the quotient by $\im(\pi)$.
            It therefore suffices to show that only finitely many $\sigma\in H^1(C,\alpha_p)$ contribute non-empty terms.
    
            Consider the following diagram \begin{equation}\label{eq_boundary_map}\begin{aligned}\xymatrix{
                0\ar[r] & k/k^p\ar[r] & H^1(C,\alpha_p)\ar[r]\ar[d]^-\theta & H^1(C,\Ga)[\Frob]\ar[r] & 0 \\
                & \prod\limits_{c\in C^{(1)}}\CH(\hat \CO_c)\ar[r]^-{\{\delta_c\}}\ar[d] & \prod\limits_{c\in C^{(1)}}H^1(\hat \CO_c,\alpha_p)\ar[d] \\
                & \prod\limits_{c\in C^{(1)}}H_k(k(c))\ar[r]^-{\{\delta_{k(c)}\}} & \prod\limits_{c\in C^{(1)}}H^1(k(c),\alpha_p),
            }\end{aligned}\end{equation} where the upper exact sequence is induced by the Frobenius sequence and the maps $\delta_c$ and $\delta_{k(c)}$ are the boundary maps associated with the $\alpha_p$-torsor $\pi$ over $\hat \CO_c$ and $k(c)$, respectively.
            For every $\lambda\in k$, we have a commutative diagram of fppf sheaves on $C$ \begin{equation*}\xymatrix{
                0\ar[r] & \alpha_p\ar[r]\ar[d]^-{\times\lambda} & \Ga\ar[r]^-{\Frob}\ar[d]^-{\times\lambda} & \Ga\ar[r]\ar[d]^-{\times\lambda^p} & 0 \\
                0\ar[r] & \alpha_p\ar[r] & \Ga\ar[r]^-{\Frob} & \Ga\ar[r] & 0.
            }\end{equation*}
            The endomorphisms $\times\lambda$ of $\alpha_p$ induce a $k$-vector space structure on $H^1(C,\alpha_p)$.
            By functoriality of the associated long exact cohomology sequence, the upper row of \eqref{eq_boundary_map} is compatible with this action, with the action $\lambda\cdot[x]=[\lambda^p x]$ on $k/k^p$, and with the usual scalar multiplication on $H^1(C,\Ga)[\Frob]$.
            Moreover, we have $\dim_k H^1(k,\alpha_p)=p-1$ and $\dim_k H^1(C,\Ga)[\Frob]\leq g$.
            Thus the upper row of (\ref{eq_boundary_map}) is an exact sequence of finite-dimensional $k$-vector spaces.
    
            Consider the specialisation map \begin{equation*}
                \rho:H^1(C,\alpha_p)\lra \prod\limits_{\substack{c\in C^{(1)} \\ k(c)/k\text{ separable}}}H^1(k(c),\alpha_p).
            \end{equation*}
            By functoriality, specialisation commutes with the endomorphisms $\times\lambda$ of $\alpha_p$, so $\rho$ is $k$-linear.
            Since $\rho$ is injective by Lemma \ref{lm_special_inj} and $H^1(C,\alpha_p)$ is finite-dimensional, there exist closed points $c_1,\cdots,c_r$ with $k(c_i)/k$ separable such that \begin{equation*}
                \tilde\rho:H^1(C,\alpha_p)\lra \prod_{i=1}^r H^1(k(c_i),\alpha_p)
            \end{equation*} is injective.
            Define \begin{equation*}
                V:=\{\sigma\in H^1(C,\alpha_p):\tilde\rho(\sigma)\in\prod_{i=1}^r\im(\delta_{k(c_i)})\}.
            \end{equation*}
            Since $H_k(k(c_i))$ is finitely generated and $H^1(k(c_i),\alpha_p)$ is killed by $p$, each group $\im(\delta_{k(c_i)})$ is finite.
            The injectivity of $\tilde\rho$ therefore implies that $V$ is finite.
            Write $\theta(\sigma)=\{\sigma_c\}_{c\in C^{(1)}}$.
            Suppose that $\pi^\sigma(\CG^\sigma(\prod_{c\in C^{(1)}}\hat \CO_c))$ is non-empty.
            Then $\sigma_c\in\im(\delta_c)$ for every $c\in C^{(1)}$.
            Commutativity of \eqref{eq_boundary_map} then gives $\sigma\in V$.
            Thus only finitely many $\sigma$ contribute non-empty terms, so \eqref{eq_twist_alpha_torsor} gives the required finiteness.
        \end{proof}
    
        Combining the finiteness result for $\alpha_p$-torsors in Proposition \ref{prop_ab_alpha_p_torsor} with the criteria for $\ker(\gamma^\flat_{C,\pi})$ established in Section \ref{sect_obstruction_exact}, we obtain the following result on finite-level torsion.
        
        \begin{corollary}\label{coro_ab_fini_sha}
            Let $A$ be a constant abelian variety.
            Assume that $C$ is proper and $p\nmid d_C$.
            Then $\Sha^1_C(A)[n]$ is finite for every positive integer $n$.
        \end{corollary}
    
        \begin{proof}
            Since $\Sha^1_C(A)[n]\simeq \bigoplus_\ell \Sha^1_C(A)[\ell^{v_\ell(n)}]$, it suffices to prove the finiteness of $\Sha^1_C(A)[\ell^r]$ for every prime $\ell$ and every positive integer $r$.
            By Lemmas \ref{lm_compair_sha_ker_sm} and \ref{lm_compair_sha_ker_prop}, we have $\CK^1_C(\CA)\simeq \Sha^1_C(A)$.
            It therefore suffices to show that $\CK^1_C(\CA)[\ell^r]$ is finitely generated.
            Applying (\ref{eq_ker_gamma_integral}) to the extension \begin{equation*}
                0\lra \CA[\ell^r]\lra \CA\stackrel{\times \ell^r\ }{\lra} \CA\lra 0,
            \end{equation*} and using the vanishing of $\CK^1_C(\CA[\ell^r])$ given by Theorem \ref{thm_finite_fini_sha} and Lemma \ref{lm_compair_sha_ker_prop}, we obtain an isomorphism \begin{equation*}
                \CK^1_C(\CA)[\ell^r]\stackrel{\sim}{\lra} \ker(\gamma^\flat_{C,\times \ell^r}).
            \end{equation*}
            If $\ell\neq p$, then $\CA[\ell^r]$ is finite \'etale of order prime to $p$, so $H^1(\bar C,\CA[\ell^r])$ is finite.
            Hence $\tilde b_{\CA[\ell^r]}(\sP_{\times\ell^r})$ is finite as a subgroup of $H^1(\bar C,\CA[\ell^r])$.
            Lemma \ref{lm_sha_exact_integral} therefore gives the finite generation of $\ker(\gamma^\flat_{C,\times\ell^r})$.
    
            Suppose now that $\ell=p$.
            By \cite[Thm. 2.4]{Bri17}, we have the following commutative diagram \begin{equation*}\begin{aligned}\xymatrix{
                & & 0\ar[d] \\
                0\ar[r] & \CA[p^r]^\circ_{\mathrm{m}}\ar[r] & \CA[p^r]^\circ\ar[d]\ar@{^(->}[dr]\ar[r] & \CA[p^r]^\circ_{\mathrm{u}}\ar[r] & 0 \\
                & 0\ar[r] & \CA[p^r]\ar[r]\ar[d] & \CA\ar@{->>}[d]_-{g_{\mathrm{m}}}\ar[r]^-{\times p^r}\ar@{->>}[dr]_-g & \CA\ar[r] & 0, \\
                & & \CA[p^r]_\et\ar[d] & \CA/\CA[p^r]^\circ_{\mathrm{m}}\ar@{->>}[r]_-{g_{\mathrm{u}}} & \CA/\CA[p^r]^\circ\ar@{->>}[u]_-h \\
                & & 0
            }\end{aligned}\end{equation*} where $\CA[p^r]_\et$ is finite \'etale, $\CA[p^r]^\circ$ is finite connected, $\CA[p^r]^\circ_{\mathrm{m}}$ is finite connected of multiplicative type, and $\CA[p^r]^\circ_{\mathrm{u}}$ is finite connected unipotent.
    
            Since $\CA[p^r]_\et$ is finite \'etale and $C$ is proper, $H^1(\bar C,\CA[p^r]_\et)$ is finite.
            This gives the finiteness of $\tilde b_{\CA[p^r]_\et}(\sP_h)$, since $\CA[p^r]_\et$ is the kernel of $h$.
            Lemma \ref{lm_sha_exact_integral} therefore gives the finite generation of $\ker(\gamma^\flat_{C,h})$.
            The group scheme $\CA[p^r]^\circ_{\mathrm{m}}$ is a finite product of group schemes of the form $\mu_{p^s}$ over $\bar k$.
            The Kummer sequence gives $H^1(\bar C,\mu_{p^s})\simeq\Pic(\bar C)[p^s]$, which is finite.
            Hence $H^1(\bar C,\CA[p^r]^\circ_{\mathrm{m}})$ is finite, and so is its subgroup $\tilde b_{\CA[p^r]^\circ_{\mathrm{m}}}(\sP_{g_{\mathrm{m}}})$.
            Applying Lemma \ref{lm_sha_exact_integral} to $g_{\mathrm{m}}$ gives the finite generation of $\ker(\gamma^\flat_{C,g_{\mathrm m}})$.
    
            Since $\CA[p^r]^\circ_{\mathrm{u}}$ is finite connected and unipotent, \cite[Thm. 5.4.8(iii)(b)]{Poo17} gives a filtration by constant subgroup schemes \begin{equation*}
                0=\CA_0\subseteq \CA_1\subseteq\cdots\subseteq \CA_s=\CA[p^r]^\circ_{\mathrm{u}}
            \end{equation*} such that each successive quotient $\CA_i/\CA_{i-1}$ is isomorphic to $\alpha_p$.
            Set $\tilde\CA:=\CA/\CA[p^r]^\circ_{\mathrm{m}}$, so that $g_{\mathrm u}$ is the quotient map $\tilde\CA\to \tilde\CA/\CA[p^r]^\circ_{\mathrm{u}}$.
            Thus $g_{\mathrm{u}}$ factors as a composition of $\alpha_p$-torsors $g_i:\tilde\CA/\CA_{i-1}\to \tilde\CA/\CA_i$.
            Each $\tilde\CA/\CA_i$ is a constant abelian scheme, so $(\tilde\CA/\CA_i)(k(c))$ is finitely generated for every closed point $c$ of $C$ by the Mordell--Weil theorem.
            Proposition \ref{prop_ab_alpha_p_torsor} therefore shows that $\ker(\gamma^\flat_{C,g_i})$ is finite for every $i$.
            By Theorem \ref{thm_finite_fini_sha} and Lemma \ref{lm_compair_sha_ker_prop}, the integral Tate--Shafarevich group of every finite constant group scheme is zero.
            Hence the maps $\eta^\flat_{C,q}$ occurring in Lemma \ref{lm_exact_desc_set}(i) are surjective for the finite kernels in these compositions.
            Applying Lemma \ref{lm_exact_desc_set}(i) successively, we conclude that $\ker(\gamma^\flat_{C,g_{\mathrm u}})$ is finite.
            Finally, since $\times p^r=h\circ g_{\mathrm u}\circ g_{\mathrm m}$, the same lemma implies that $\ker(\gamma^\flat_{C,\times p^r})$ is finitely generated.
        \end{proof}

    \subsection{Tate--Shafarevich group for abelian varieties}
    
        We can now deduce the finiteness of the full Tate--Shafarevich group.
    
        \begin{theorem}\label{thm_ab_fini_sha}
            Let $A_k$ be an abelian variety over $k$, and set $A:=A_k\times_k K$.
            Assume one of the following \begin{enumerate}[(i)]
                \item $C$ is proper and $p\nmid d_C$;
                \item $C$ is proper, $C(\hat k_v)\neq\emptyset$ for all $v\in \Omega_k$, and $\Sha^1(k,A_k)$ is finite.
            \end{enumerate}
            Then $\Sha^1_C(A)$ is finite.
        \end{theorem}
    
        \begin{proof}
            By Lemmas \ref{lm_compair_sha_ker_sm} and \ref{lm_compair_sha_ker_prop}, we identify $\Sha^1_C(A)$ with $\CK^1_C(\CA)$.
            Choose a finite Galois extension $l/k$ with Galois group $\Gamma$ such that $C(l)\neq\emptyset$.
            The Hochschild--Serre spectral sequence gives the following diagram \begin{equation*}\xymatrix{
                & H^1(\Gamma,A_l(C_l)/A_l(l)) \\
                0\ar[r] & H^1(\Gamma,A_l(C_l))\ar[r]\ar[u] & H^1(C,\CA)\ar[r] & H^1(C_l,\CA) \\
                & H^1(\Gamma,A_l(l))\ar[u]\ar@{^(->}[r]\ar[ur]^-{\varphi_\CA} & H^1(k,A_k).\ar[u]^-{\rho_\CA}
            }\end{equation*}
            Since $A_l(C_l)/A_l(l)$ is a finitely generated abelian group by the Lang--N\'eron theorem, $H^1(\Gamma,A_l(C_l)/A_l(l))$ is finite.
            The group $\im(\varphi_\CA)\cap \CK^1_C(\CA)$ is contained in $\im(\rho_\CA)\cap \CK^1_C(\CA)$, which is finite by Lemma \ref{lm_constant_fini}.
            It follows that the kernel of \begin{equation*}
                \Sha^1_C(A)\lra \Sha^1_{C_l}(A)
            \end{equation*} is finite.
            It therefore suffices to prove the finiteness of $\Sha^1_{C_l}(A)$ to obtain that of $\Sha^1_C(A)$, so we may assume that $C(k)\neq\emptyset$.
    
            Since $\Sha^1_C(A)[\ell^r]$ is finite for every prime $\ell$ and every positive integer $r$ by Corollary \ref{coro_ab_fini_sha}, $\Sha^1_C(A)\{\ell\}$ is finite if and only if $T_\ell\Sha^1_C(A)=0$.
            This vanishing follows from Lemma \ref{lm_Tate_mod_zero}.
            To prove that $\Sha^1_C(A)$ is finite, it therefore remains to show that $\Sha^1_C(A)\{\ell\}=0$ for all but finitely many $\ell\neq p$.
            The required vanishing follows from a finite coefficient version of the Tate conjecture \begin{equation*}
                \Hom_k(J_k,A_k)\otimes_\BZ \BZ/\ell \stackrel{\sim}{\lra} \Hom_{\Gamma_k}(J_k[\ell],A_k[\ell]),
            \end{equation*} which holds for all but finitely many $\ell\neq p$ (cf. \cite[Coro. 2.7]{Zar14}).
            The finite-level identifications and compatibility established in the proof of Lemma \ref{lm_Tate_mod_zero} show that the natural map \begin{equation*}
                A(K)/\ell\longrightarrow H^1(\bar C,\CA[\ell])^{\Gamma_k}
            \end{equation*} is surjective for every such $\ell$.
            Together with \eqref{eq_claim_ker_zero}, this gives $\Sha^1_C(A)[\ell]=0$, as desired.
        \end{proof}

    \subsection{Tate--Shafarevich group for semi-abelian varieties}

        Combining the multiplicative and abelian cases, we obtain the following finiteness theorem for constant semi-abelian varieties.

        \begin{theorem}\label{thm_semi_ab_fini_sha}
            Let $S_k$ be a semi-abelian variety over $k$ with abelian quotient $A_k$, and set $S:=S_k\times_k K$.
            Assume one of the following \begin{enumerate}[(i)]
                \item $C$ is proper and $p\nmid d_C$;
                \item $C$ is proper, $C(\hat k_v)\neq\emptyset$ for all $v\in\Omega_k$, and $\Sha^1(k,A_k)$ is finite.
            \end{enumerate}
            Then $\CK^1_C(\CS)$ is finitely generated and $\Sha^1_C(S)$ is finite.
        \end{theorem}

        \begin{proof}
            Write $S_k$ as an extension \begin{equation*}
                0\lra T_k\lra S_k\stackrel{\pi}{\lra} A_k\lra0,
            \end{equation*} where $T_k$ is its maximal torus.
            By Theorem \ref{thm_mult_fini_sha}, $\CK^1_C(\CT)$ is finitely generated.
            Choose a finite separable extension $l/k$ such that $T_l\simeq\Gm^d$.
            The restriction map $\tilde b_\CT:H^1(C,\CT)\to H^1(\bar C,\CT)$ factors through $H^1(C_l,\CT_l)\simeq\Pic(C_l)^d$, which is finitely generated by \cite[Coro. 2]{Kah06}.
            Hence $\tilde b_\CT(\sP_\pi)$ is finitely generated as a subgroup of the image of $\tilde b_\CT$.
            By Theorem \ref{thm_ab_fini_sha} and Lemma \ref{lm_compair_sha_ker_prop}, $\CK^1_C(\CA)\simeq\Sha^1_C(A)$ is finite.

            In case (i), the pair $(C,S_k)$ satisfies $(\dagger)$ by definition.
            In case (ii), we first show that $\Sha^1(k,S_k)$ is finite.
            As in the proof of Lemma \ref{lm_sha_exact_constant}(ii), there is a finite set $\Sigma$ of places of $k$ such that the boundary map $A_k(\hat k_v)\to H^1(\hat k_v,T_k)$ is zero for every $v\notin\Sigma$.
            The kernel of $\Sha^1(k,S_k)\to\Sha^1(k,A_k)$ is therefore contained in the image of $\Sha^1_\Sigma(k,T_k)$, which is finite as shown in the proof of Theorem \ref{thm_mult_fini_sha}.
            Since $\Sha^1(k,A_k)$ is finite by assumption, $\Sha^1(k,S_k)$ is also finite, so $(C,S_k)$ satisfies $(\dagger)$ in case (ii).
            Lemma \ref{lm_sha_exact_integral} now gives the finite generation of $\CK^1_C(\CS)$.
            The quotient $\Sha^1_C(S)$ is therefore finitely generated by Lemma \ref{lm_compair_sha_ker_sm} and, being torsion, finite.
        \end{proof}

%% file: sect_counterexample.tex
\section{A counterexample for unipotent groups}\label{sect_unipotent_counterexample}

    In this section, we give an example of a curve $C$ and a unipotent group $U_k$ over $k$ for which $\Sha^1_C(U)$ is infinite.
    The group $U_k$ fits into an exact sequence \begin{equation*}
        0\lra\Res_{k^{1/p}/k}(\alpha_p)\lra U_k\lra\Res_{k^{1/p}/k}(\Gm)/\Gm\lra0.
    \end{equation*}
    In a subsequent manuscript, we will extend this example to proper curves $C$ of positive genus for which the absolute Frobenius induces the zero map on $H^1(C,\CO_C)$.
    For such a curve, $\Sha^1_C(U)$ is infinite whenever $U_k$ is a smooth connected commutative $p$-torsion $k$-wound unipotent group that becomes split over $k^{1/p}$ and contains a closed $k$-subgroup isomorphic to $\Res_{k^{1/p}/k}(\alpha_p)$.

    \vspace{0.5em}
    Let $k=\BF_3(t)$, let $E/k$ be the supersingular elliptic curve given by $y^2=x^3-x$, and put $K=k(E)$.
    Then $\dim_k H^1(E,\CO_E)=1$, and the absolute Frobenius acts as zero on $H^1(E,\CO_E)$.
    For $i=1,2$, put $k_i=\BF_3(t^{1/3^i})$, $E_i=E\times_k k_i$ and $K_i=k_iK$.
    Denote the projections $E_1\to E$ and $E_2\to E_1$ by $f$ and $g$, respectively, and write $s=t^{1/3}$.

    For a $k$-group scheme $G_k$, write $\CG=G_k\times_k E$ and $G=G_k\times_k K$, and denote the restriction map $H^1(E,\CG)\to H^1(K,G)$ by $r_\CG$.
    Denote its kernel by $\sK_E(G)$.
    Before defining $U_k$, we give some properties of $\Res_{k_1/k}(\alpha_p)$ and $\Res_{k_1/k}(\Gm)/\Gm$ over $K$.

    \vspace{0.5em}
    For $z=(z_0,z_1,z_2)\in \Ga^3$, define \begin{equation*}
        P(z)=z_0^3+tz_1^3+t^2z_2^3,\qquad F_k=\ker(P:\Ga^3\lra\Ga).
    \end{equation*}
    The homomorphism $P$ is faithfully flat, since $k[z_0,z_1,z_2]$ is free of rank three over $k[P,z_1,z_2]$.
    The identity $(z_0+sz_1+s^2z_2)^3=P(z_0,z_1,z_2)$ identifies $F_k$ with $\Res_{k_1/k}(\alpha_3)$.
    Put $M=kK^3=K_1^3$.

    \begin{lemma}\label{counterexample_lm_F_cohomology}
        One has $H^1(k,F_k)=0$, $H^1(K,F)\simeq K/M$ and $\sK_E(F)=0$.
    \end{lemma}
    \begin{proof}
        Since $t$ is a $3$-basis of $k$, the homomorphism $P:k^{\oplus3}\to k$ is surjective, so $H^1(k,F_k)=0$.
        Geometric integrality of $E$ implies that $1,t,t^2$ form a basis of $kK^3$ over $K^3$.
        Thus $P:K^{\oplus3}\to K$ is injective with image $M$, and the cohomology sequence of $P$ identifies $H^1(K,F)$ with $K/M$.

        Let $T\to E$ be a generically trivial $\CF$-torsor.
        On an affine open $\Spec(A)\subseteq E$, the vanishing of $H^1(A,\Ga^3)$ allows us to write $T$ as $P(z)=b$ for some $b\in A$.
        Let $(z_i)_i\in K^3$ be a generic section.
        Since $z_0+sz_1+s^2z_2$ has cube $b$, it belongs to the normal ring $A\otimes_k k_1$.
        Comparing coefficients in the basis $1,s,s^2$ gives $z_i\in A$, so the generic section extends over each affine open.
        Since $T\to E$ is separated and each non-empty overlap is integral, the extensions agree on overlaps because they restrict to the same generic section.
        They therefore glue to a global section, proving $\sK_E(F)=0$.
    \end{proof}

    Put $W_k=\Res_{k_1/k}(\Gm)/\Gm$.
    For a $k$-algebra $B$, let $\partial_s$ be the $B$-derivation of $B\otimes_k k_1$ determined by $\partial_s(s)=1$.
    Define the logarithmic derivative \begin{equation}\label{counterexample_eq_log_coordinates}
        \dlog_s:(B\otimes_k k_1)^\times\lra B\otimes_k k_1,\qquad w\longmapsto\frac{\partial_s(w)}{w}=\xi_0(w)+s\xi_1(w)+s^2\xi_2(w),
    \end{equation} where $\xi_i(w)\in B$ for $i=0,1,2$.
    By \cite[Ch. VI, Prop. 5.3]{Oes84}, the logarithmic coordinates identify $W_k$ with the subgroup of $\Ga^3$ given by $P(h_0,h_1,h_2)=h_2$.
    We use this identification to write $h=(h_0,h_1,h_2)$ for a point of $W_k$.
    The quotient sequence \begin{equation}\label{counterexample_eq_Weil_quotient}
        0\lra\Gm\lra\Res_{k_1/k}(\Gm)\stackrel{\dlog_s}{\lra}\{h\in\Ga^3:P(h)=h_2\}\lra0
    \end{equation} gives $W(K)=\dlog_s(K_1^\times)$ by Hilbert's Theorem 90.

    \begin{lemma}\label{counterexample_lm_W_cohomology}
        The generic kernel $\sK_E(W)$ is finite and is isomorphic to $\Pic(E_1)/f^*\Pic(E)$.
    \end{lemma}
    \begin{proof}
        Taking cohomology of \eqref{counterexample_eq_Weil_quotient} over $E$ and $K$ gives a commutative diagram with exact rows \begin{equation*}\xymatrix{
            \Pic(E)\ar[r]^-{f^*}\ar[d] & \Pic(E_1)\ar[r]\ar[d] & H^1(E,\CW)\ar[r]\ar[d] & \Br(E)\ar[d] \\
            \Pic(K)\ar[r] & \Pic(K_1)\ar[r] & H^1(K,W)\ar[r] & \Br(K).
        }\end{equation*}
        The first two terms of the bottom row are zero, and the last vertical map is injective because $E$ is regular.
        A diagram chase therefore gives \begin{equation}\label{counterexample_eq_W_generic_kernel}
            \sK_E(W)\simeq\Pic(E_1)/f^*\Pic(E).
        \end{equation}
        The group $\Pic(E_1)$ is finitely generated by \cite[Coro. 2]{Kah06}.
        For $e_1\in E_1^{(1)}$ with image $e\in E^{(1)}$, one has \begin{equation*}
            f^*f_*[e_1]=[k(e_1):k(e)]f^*[e]=[k(e_1):k(e)]e_f(e_1/e)[e_1]=3[e_1].
        \end{equation*}
        Thus the quotient in \eqref{counterexample_eq_W_generic_kernel} is $3$-torsion and hence finite.
    \end{proof}

    The description of permawound unipotent groups in \cite[Thm. 9.6]{Ros25} motivates the following construction of an extension of $W_k$ by $F_k$.
    Define \begin{equation*}
        U_k=\{(h_0,h_1,h_2,z_0,z_1,z_2)\in\Ga^6:P(h_0,h_1,h_2)=h_2,\ P(z_0,z_1,z_2)=h_0\}.
    \end{equation*}

    \begin{proposition}\label{counterexample_prop_group}
        The group $U_k$ is smooth, connected, commutative, $3$-torsion and unipotent.
        There is an isomorphism $(U_k)_{k_1}\simeq\Ga^4$, and projection onto $h=(h_0,h_1,h_2)$ gives the exact sequence \begin{equation}\label{counterexample_eq_extension}
            0\lra F_k\lra U_k\lra W_k\lra0,
        \end{equation} where $F_k\simeq\Res_{k_1/k}(\alpha_3)$ and $W_k\simeq\Res_{k_1/k}(\Gm)/\Gm$.
    \end{proposition}
    \begin{proof}
        The projection $U_k\to W_k$ is the base change of $P$ along $h\mapsto h_0$, and its kernel is $F_k$.
        The defining equations are additive, so $U_k$ is a commutative $3$-torsion subgroup of $\Ga^6$, and hence unipotent.
        Their differentials are $-\drv(h_2)$ and $-\drv(h_0)$, which are everywhere independent.
        Thus $U_k$ is smooth of dimension four.
        Over $k_1$, put $u=z_0+sz_1+s^2z_2$ and $v=h_0+sh_1+s^2h_2$.
        The equations give \begin{equation*}
            h_0=u^3,\qquad h_2=v^3,\qquad h_1=s^{-1}(v-u^3-s^2v^3),\qquad z_0=u-sz_1-s^2z_2.
        \end{equation*}
        These formulas and the definitions of $u,v$ give mutually inverse additive changes of coordinates.
        Consequently, the coordinates $u,v,z_1,z_2$ define an isomorphism $(U_k)_{k_1}\simeq\Ga^4$, proving the connectedness.
    \end{proof}

    \begin{remark}
        The group $U_k$ is also $k$-wound.
        To see this, eliminate $h_0$ using $h_0=P(z)$ to obtain \begin{equation*}
            z_0^9+t^3z_1^9+t^6z_2^9+th_1^3+t^2h_2^3-h_2=0.
        \end{equation*}
        Suppose that a $k$-morphism $\BA^1_k\to U_k$ is non-constant, and view its coordinate functions as polynomials in the coordinate $T$ on $\BA^1_k$.
        At least one of $z_0,z_1,z_2,h_1,h_2$ is non-constant, since $h_0=P(z)$.
        Set \begin{equation*}
            D=\max\{9\deg z_0,9\deg z_1,9\deg z_2,3\deg h_1,3\deg h_2\}>0,
        \end{equation*} omitting zero polynomials.
        The linear term $h_2$ has degree strictly smaller than $D$ and therefore does not contribute to the coefficient of $T^D$.
        For $0\le i\le2$, let $A_i$ be the leading coefficient of $z_i$ if $9\deg z_i=D$, and put $A_i=0$ otherwise.
        For $j=1,2$, define $B_j$ similarly using the condition $3\deg h_j=D$.
        At least one of these coefficients is non-zero by the definition of $D$.
        Comparing the coefficients of $T^D$ gives \begin{equation*}
            A_0^9+t^3A_1^9+t^6A_2^9+tB_1^3+t^2B_2^3=(A_0^3+tA_1^3+t^2A_2^3)^3+tB_1^3+t^2B_2^3=0.
        \end{equation*}
        Since $k=k^3\oplus tk^3\oplus t^2k^3$, the three terms in the last expression belong to distinct summands and must vanish separately.
        Hence $B_1=B_2=0$ and $A_0^3+tA_1^3+t^2A_2^3=0$.
        Applying the same direct-sum decomposition to this last equality gives $A_0=A_1=A_2=0$, a contradiction.
        Thus every $k$-morphism $\BA^1_k\to U_k$ is constant.
    \end{remark}

    \begin{theorem}\label{counterexample_thm_counterexample}
        With the notation above, the Tate--Shafarevich group $\Sha^1_E(U)$ is infinite.
    \end{theorem}

    By Proposition \ref{counterexample_prop_group}, the group $U_k$ is smooth.
    Local injectivity from \cite[Thm. 1.1.1]{BCS25} gives $\sK_E(U)\subseteq\CK^1_E(\CU)$, and Lemma \ref{lm_compair_sha_ker_sm} then gives the exact sequence \begin{equation}\label{counterexample_eq_integral_generic}
        0\lra\sK_E(U)\lra\CK^1_E(\CU)\stackrel{r_\CU}{\lra}\Sha^1_E(U)\lra0.
    \end{equation}
    To prove the theorem, we first show that $\CK^1_E(\CU)$ is infinite and then prove that $\sK_E(U)$ is finite.

    \begin{proposition}\label{counterexample_prop_integral_infinite}
        For the supersingular elliptic curve $E$ above, the group $\CK^1_E(\CU)$ is infinite.
    \end{proposition}
    \begin{proof}
        Put $V=H^1(E,\CO_E)$.
        The cohomology sequence of $P$ over $E$ gives the exact sequence \begin{equation*}
            k^{\oplus3}\stackrel{P}{\lra}k\lra H^1(E,\CF)\lra V^{\oplus3}\stackrel{P_*}{\lra} V.
        \end{equation*}
        The first map is surjective since $H^1(k,F_k)=0$ by Lemma \ref{counterexample_lm_F_cohomology}.
        Hence \begin{equation*}
            H^1(E,\CF)\simeq\ker(P_*:V^{\oplus3}\lra V).
        \end{equation*}
        Since $E$ is supersingular, the absolute Frobenius acts as zero on $V$. 
        Thus \begin{equation*}
            P_*(\alpha_0,\alpha_1,\alpha_2)=\Frob(\alpha_0)+t\Frob(\alpha_1)+t^2\Frob(\alpha_2)=0.
        \end{equation*}
        Since $\dim_k V=1$, this identifies $H^1(E,\CF)$ with $V^{\oplus3}\simeq k^{\oplus3}$ as additive groups.

        The extension \eqref{counterexample_eq_extension} induces an exact sequence \begin{equation*}
            \CW(E)\stackrel{\delta_E}{\lra}H^1(E,\CF)\stackrel{j_E}{\lra}H^1(E,\CU).
        \end{equation*}
        Since $W_k$ is affine and $H^0(E,\CO_E)=k$, we have $\CW(E)=W_k(k)$.
        By functoriality, $\delta_E$ factors through $H^1(k,F_k)=0$, so $j_E$ is injective.
        Consequently, $A:=j_E(H^1(E,\CF))$ is an infinite subgroup of $H^1(E,\CU)$.

        We next show that $A\subseteq\CK_E^1(\CU)$.
        Let $e$ be a closed point of $E$ and put $l=k(e)$.
        If $l/k$ is separable, then $t$ remains a $3$-basis of $l$, and hence $P(l^{\oplus3})=l$.
        Thus $H^1(l,F_k)=0$, so every class in $A$ restricts to zero in $H^1(l,U_k)$.
        If $l/k$ is inseparable, then $t\in l^3$.
        Indeed, both $k$ and $l$ have degree of imperfection one, and if $t\notin l^3$, then the map $\Omega^1_{k/\BF_3}\otimes_k l\to\Omega^1_{l/\BF_3}$ would be an isomorphism, forcing $l/k$ to be separable.
        It follows that $k_1\subseteq l$, so Proposition \ref{counterexample_prop_group} gives $(U_k)_l\simeq\Ga^4$ and therefore $H^1(l,U_k)=0$.
        In either case, a $\CU$-torsor representing a class in $A$ has a section over $l$.
        Since this torsor is smooth over $E$, Hensel's lemma lifts the section to a section over $\widehat{\CO}_{E,e}$.
        Since $e$ is arbitrary, $A\subseteq\CK_E^1(\CU)$, proving that $\CK_E^1(\CU)$ is infinite.
    \end{proof}

    \begin{proposition}\label{counterexample_prop_generic_kernel_finite}
        The generic kernel $\sK_E(U)$ is finite.
    \end{proposition}

    By the defining equations of $U_k$, the fibre of $U\to W$ at $h=(h_0,h_1,h_2)\in W(K)$ is the $F$-torsor $P(z)=h_0$.
    In the cohomology sequence of $P$, the boundary map sends $a\in K$ to the class of the torsor $P(z)=a$, which corresponds to $[a]\in K/M$ under the identification of Lemma \ref{counterexample_lm_F_cohomology}.
    Hence the boundary map of \eqref{counterexample_eq_extension} is \begin{equation*}
        \delta_K:W(K)\lra H^1(K,F)=K/M,\qquad (h_0,h_1,h_2)\mapsto[h_0].
    \end{equation*}
    We call a class in $K/M$ integral if it belongs to $\im(r_\CF)$, where $r_\CF:H^1(E,\CF)\to H^1(K,F)$ is the restriction map.
    If $[q]$ is integral, its restriction to $\CO_{E,e}$ has a regular representative for every $e\in E^{(1)}$, so $q\in M+\CO_{E,e}$.
    Consequently, the relative differential $\drv_{K/k}(q)$ belongs to $\Omega^1_{E/k,e}$ at every closed point.

    Using \eqref{counterexample_eq_log_coordinates}, put \begin{equation*}
        \sT:=\{w\in K_1^\times:[\xi_0(w)]\in\im(r_\CF)\}.
    \end{equation*}
    This is a multiplicative subgroup of $K_1^\times$.
    For $e\in E^{(1)}$, let $a(e)$ be the largest integer $a\ge0$ such that $k_a:=\BF_3(t^{1/3^a})$ embeds into $k(e)$ over $k$.
    This integer is finite, and $k(e)/k_{a(e)}$ is separable.
    Indeed, both fields have degree of imperfection one, and if this extension were inseparable, the $3$-basis element $t^{1/3^{a(e)}}$ would become a cube in $k(e)$, contradicting maximality.
    Let $e_i$ be the unique point of $E_i$ above $e$ for $i=1,2$.

    \begin{lemma}\label{counterexample_lm_local_valuation}
        Let $w\in\sT$ and let $e\in E^{(1)}$ satisfy $a(e)=1$.
        Then \begin{equation}\label{counterexample_eq_valuation_constraint}
            \ord_{e_1}(w)\in3\BZ.
        \end{equation}
    \end{lemma}
    \begin{proof}
        With $a(e)=1$, choose $\tilde t_1\in\CO_{E,e}$ lifting $s\in k(e)$.
        Put $\varpi_e:=t-\tilde t_1^3$.
        This is a uniformiser of $\CO_{E,e}$.
        To see this, let $\fm$ be the maximal ideal of $\CO_{E,e}$ and consider \begin{equation*}
            \CO_{E_1,e_1}=\CO_{E,e}\otimes_k k_1\simeq\CO_{E,e}[T]/(T^3-\varpi_e),
        \end{equation*} where $T$ maps to $s-\tilde t_1$.
        If $\varpi_e\in\fm^2$, the maximal ideal $(\fm,T)$ of this ring would have a two-dimensional cotangent space, since its defining relation has no linear term.
        This contradicts the regularity of the one-dimensional local ring of the smooth curve $E_1$.
        Hence $\varpi_e\notin\fm^2$, proving the assertion.
        It also follows that $\varpi_{e_1}:=s-\tilde t_1$ is a uniformiser of $\CO_{E_1,e_1}$.
        Since $k(e)/k_1$ is separable, $\Omega^1_{k(e)/k}$ is generated by the non-zero differential of $s$.
        The cotangent sequence and Nakayama's lemma therefore show that $\drv_{K/k}(\tilde t_1)$ is a basis of $\Omega^1_{E/k,e}$.

        Write $w=\varpi_{e_1}^{\ord_{e_1}(w)}u$ with $u\in\CO_{E_1,e_1}^\times$, and let $\bar n\in\BF_3$ be the image of $\ord_{e_1}(w)$.
        Since $\partial_s$ preserves $\CO_{E_1,e_1}$ and $\partial_s(\varpi_{e_1})=1$, logarithmic differentiation gives \begin{equation*}
            \frac{\partial_s(w)}{w}=\frac{\bar n}{s-\tilde t_1}+\frac{\partial_s(u)}{u}=\frac{\bar n(\tilde t_1^2+s\tilde t_1+s^2)}{\varpi_e}+\frac{\partial_s(u)}{u}.
        \end{equation*}
        Since $\partial_s(u)\in\CO_{E_1,e_1}$ and $u\in\CO_{E_1,e_1}^\times$, the quotient $\partial_s(u)/u$ belongs to $\CO_{E_1,e_1}$.
        The identification $\CO_{E_1,e_1}=\CO_{E,e}\otimes_k k_1$ gives $1,s,s^2$ as a basis over $\CO_{E,e}$, so the coefficients of $\partial_s(u)/u$ in this basis all belong to $\CO_{E,e}$.
        Taking the coefficient of $1$ in the displayed identity gives \begin{equation*}
            \xi_0(w)=\frac{\bar n\tilde t_1^2}{\varpi_e}+r,\qquad r\in\CO_{E,e}.
        \end{equation*}
        As $\drv_{K/k}(\varpi_e)=0$, this gives \begin{equation*}
            \drv_{K/k}(\xi_0(w))=\frac{2\bar n\tilde t_1}{\varpi_e}\,\drv_{K/k}(\tilde t_1)+\drv_{K/k}(r).
        \end{equation*}
        The element $\tilde t_1$ is a unit because its residue has cube $t\neq0$.
        If $\bar n\neq0$, the first term has a simple pole with non-zero leading coefficient, whereas the second is regular.
        This contradicts the regularity of $\drv_{K/k}(\xi_0(w))$ for $w\in\sT$, proving \eqref{counterexample_eq_valuation_constraint}.
    \end{proof}

    Define the subgroups $\Lambda$ and $\Lambda_{\mathrm{prin}}$ of $\Div(E_1)$ by \begin{equation*}
        \Lambda:=f^*\Div(E)+g_*\Div(E_2),\qquad \Lambda_{\mathrm{prin}}:=f^*\Prin(E)+g_*\Prin(E_2),
    \end{equation*} where $\Prin$ denotes the subgroup of principal divisors.

    \begin{corollary}\label{counterexample_coro_divisor_constraint}
        The divisor map on $K_1^\times$ sends $\sT$ into $\Lambda$.
    \end{corollary}

    \begin{proof}
        For $e\in E^{(1)}$, the two summands of $\Lambda$ contribute at $e_1$ multiples of the ramification index of $f$ at $e_1$ and of $[k(e_2):k(e_1)]$, respectively.
        If $a(e)=0$, then $k(e)/k$ is separable, so $[k(e_1):k(e)]=3$ and the ramification index of $f$ is one.
        Thus the pullback summand allows every integer coefficient at $e_1$.
        If $a(e)=1$, the ramification index of $f$ is three and $[k(e_2):k(e_1)]=3$, so the allowed coefficients are exactly the multiples of three.
        If $a(e)\geq2$, then $k_2\subseteq k(e)$ and $[k(e_2):k(e_1)]=1$, so the pushforward summand allows every integer coefficient at $e_1$.
        Since the generators of $\Lambda$ are supported at single points, these conditions characterise membership in $\Lambda$.
        Lemma \ref{counterexample_lm_local_valuation} gives $\ord_{e_1}(w)\in3\BZ$ for every $w\in\sT$ whenever $a(e)=1$, so $\operatorname{div}(\sT)\subseteq\Lambda$.
    \end{proof}

    We use this inclusion to control the integral boundary image through divisor relations.

    \begin{lemma}\label{counterexample_lm_integral_boundary}
        The group $\delta_K(W(K))\cap\im(r_\CF)$ is finite.
    \end{lemma}
    \begin{proof}
        Put \begin{equation*}
            \sN:=k_1^\times K^\times\Norm_{K_2/K_1}(K_2^\times)\subseteq K_1^\times.
        \end{equation*}
        We first prove that $[\xi_0(w)]=0$ for every $w\in\sN$.
        For $w\in k_1^\times$, the coordinates belong to $k\subseteq M$.
        For $w\in K^\times$, all logarithmic coordinates are zero.
        Finally, write $u\in K_2$ as $u=a_0+a_1t^{1/9}+a_2t^{2/9}$ with $a_i\in K_1$.
        Pure inseparability of $K_2/K_1$ gives \begin{equation*}
            \Norm_{K_2/K_1}(u)=u^3=a_0^3+sa_1^3+s^2a_2^3\in M(s).
        \end{equation*}
        Since $\partial_s$ preserves $M(s)$, the logarithmic derivative of this norm has coefficients in $M$ with respect to $1,s,s^2$.
        In particular, $\xi_0(\Norm_{K_2/K_1}(u))\in M$.
        By additivity of logarithmic differentiation, $[\xi_0(w)]=0$ for every $w\in\sN$, and hence $\sN\subseteq\sT$.

        The elements of $k_1^\times$ have divisor $0$, while the divisors of elements of $K^\times$, viewed as functions on $E_1$, form $f^*\Prin(E)$.
        Since the divisor of a field norm is the pushforward of the divisor, the norms from $K_2^\times$ contribute exactly $g_*\Prin(E_2)$.
        Thus \begin{equation*}
            \operatorname{div}(\sN)=\Lambda_{\mathrm{prin}}.
        \end{equation*}
        Since $E_1$ is proper and geometrically integral, a rational function on $E_1$ with divisor $0$ belongs to $k_1^\times\subseteq\sN$.
        By Corollary \ref{counterexample_coro_divisor_constraint}, the divisor map therefore induces an injection \begin{equation*}
            \sT/\sN\lhook\joinrel\lra\Lambda/\Lambda_{\mathrm{prin}}.
        \end{equation*}
        Note that there is a surjection from $\Pic(E)\oplus\Pic(E_2)$ onto $\Lambda/\Lambda_{\mathrm{prin}}$.
        Both Picard groups are finitely generated by \cite[Coro. 2]{Kah06}, so $\sT/\sN$ is finitely generated.
        The homomorphism $w\mapsto[\xi_0(w)]$ on $\sT$ vanishes on $\sN$ and hence factors through $\sT/\sN$.
        For $w\in K_1^\times$, the formula for $\delta_K$ gives $\delta_K(\dlog_s(w))=[\xi_0(w)]$, and this class lies in $\im(r_\CF)$ precisely when $w\in\sT$.
        Conversely, if $\delta_K(h)\in\im(r_\CF)$ for some $h\in W(K)$, then $W(K)=\dlog_s(K_1^\times)$ lets us choose $w\in K_1^\times$ with $\dlog_s(w)=h$, and the equality $[\xi_0(w)]=\delta_K(h)$ implies that $w\in\sT$.
        Thus the image of the induced homomorphism is \begin{equation*}
            \{[\xi_0(w)]:w\in\sT\}=\delta_K(W(K))\cap\im(r_\CF).
        \end{equation*}
        This image is therefore finitely generated and, as a subgroup of $K/M$, is $3$-torsion.
        Hence it is finite.
    \end{proof}

    \begin{proof}[Proof of Proposition \ref{counterexample_prop_generic_kernel_finite}]
        The cohomology sequences of \eqref{counterexample_eq_extension} give the commutative diagram with exact rows \begin{equation*}\xymatrix{
            \CW(E)\ar[r]^-{\delta_E}\ar[d] & H^1(E,\CF)\ar[r]^-{j_E}\ar[d]^-{r_\CF} & H^1(E,\CU)\ar[r]\ar[d] & H^1(E,\CW)\ar[d] \\
            W(K)\ar[r]^-{\delta_K} & H^1(K,F)\ar[r] & H^1(K,U)\ar[r] & H^1(K,W).
        }\end{equation*}
        As in the proof of Proposition \ref{counterexample_prop_integral_infinite}, the map $j_E$ is injective.
        By Lemma \ref{counterexample_lm_F_cohomology}, $r_\CF$ is injective, so a diagram chase identifies \begin{equation*}
            \ker(\sK_E(U)\lra\sK_E(W))\simeq\delta_K(W(K))\cap\im(r_\CF).
        \end{equation*}
        The right-hand group is finite by Lemma \ref{counterexample_lm_integral_boundary}, and $\sK_E(W)$ is finite by Lemma \ref{counterexample_lm_W_cohomology}.
        Thus $\sK_E(U)$ is finite.
    \end{proof}

%% file: reference.bib
@article {Con12b,
    AUTHOR = {Conrad, Brian},
     TITLE = {Weil and {G}rothendieck approaches to adelic points},
   JOURNAL = {Enseign. Math. (2)},
  FJOURNAL = {L'Enseignement Math\'{e}matique. Revue Internationale. 2e
              S\'{e}rie},
    VOLUME = {58},
      YEAR = {2012},
    NUMBER = {1-2},
     PAGES = {61--97},
      ISSN = {0013-8584},
   MRCLASS = {14-02 (01A60 01A70 14-03 14G25)},
  MRNUMBER = {2985010},
MRREVIEWER = {J\"{o}rg\ Jahnel},
       DOI = {10.4171/LEM/58-1-3},
       URL = {https://doi.org/10.4171/LEM/58-1-3},
}

@book {Poo17,
    AUTHOR = {Poonen, Bjorn},
     TITLE = {Rational points on varieties},
    SERIES = {Graduate Studies in Mathematics},
    VOLUME = {186},
 PUBLISHER = {American Mathematical Society, Providence, RI},
      YEAR = {2017},
     PAGES = {xv+337},
      ISBN = {978-1-4704-3773-2},
   MRCLASS = {14G05 (11G35)},
  MRNUMBER = {3729254},
MRREVIEWER = {Daniel\ Loughran},
       DOI = {10.1090/gsm/186},
       URL = {https://doi.org/10.1090/gsm/186},
}

@article {HS22,
    AUTHOR = {Harari, David and Szamuely, Tam\'{a}s},
     TITLE = {On {T}ate-{S}hafarevich groups of one-dimensional families of
              commutative group schemes over number fields},
   JOURNAL = {Math. Z.},
  FJOURNAL = {Mathematische Zeitschrift},
    VOLUME = {302},
      YEAR = {2022},
    NUMBER = {2},
     PAGES = {935--948},
      ISSN = {0025-5874,1432-1823},
   MRCLASS = {14L15 (14G25)},
  MRNUMBER = {4480216},
MRREVIEWER = {Alan\ Koch},
       DOI = {10.1007/s00209-022-03080-x},
       URL = {https://doi.org/10.1007/s00209-022-03080-x},
}

@article {ST20,
    AUTHOR = {Sa\"{\i}di, Mohamed and Tamagawa, Akio},
     TITLE = {On the arithmetic of abelian varieties},
   JOURNAL = {J. Reine Angew. Math.},
  FJOURNAL = {Journal f\"{u}r die Reine und Angewandte Mathematik. [Crelle's
              Journal]},
    VOLUME = {762},
      YEAR = {2020},
     PAGES = {1--33},
      ISSN = {0075-4102,1435-5345},
   MRCLASS = {11G10 (14K15)},
  MRNUMBER = {4195654},
MRREVIEWER = {Timo\ Keller},
       DOI = {10.1515/crelle-2018-0024},
       URL = {https://doi.org/10.1515/crelle-2018-0024},
}

@book {Mil06,
    AUTHOR = {Milne, J. S.},
     TITLE = {Arithmetic duality theorems},
   EDITION = {Second},
 PUBLISHER = {BookSurge, LLC, Charleston, SC},
      YEAR = {2006},
     PAGES = {viii+339},
      ISBN = {1-4196-4274-X},
   MRCLASS = {14F20 (11G25 11G35 11R34 12G10)},
  MRNUMBER = {2261462},
}

@article {DH19,
    AUTHOR = {Demarche, Cyril and Harari, David},
     TITLE = {Artin-{M}azur-{M}ilne duality for fppf cohomology},
   JOURNAL = {Algebra Number Theory},
  FJOURNAL = {Algebra \& Number Theory},
    VOLUME = {13},
      YEAR = {2019},
    NUMBER = {10},
     PAGES = {2323--2357},
      ISSN = {1937-0652,1944-7833},
   MRCLASS = {14H25 (11G20)},
  MRNUMBER = {4047636},
MRREVIEWER = {Vlad\ Alexandru\ Matei},
       DOI = {10.2140/ant.2019.13.2323},
       URL = {https://doi.org/10.2140/ant.2019.13.2323},
}

@book {Mat80,
    AUTHOR = {Matsumura, Hideyuki},
     TITLE = {Commutative algebra},
    SERIES = {Mathematics Lecture Note Series},
    VOLUME = {56},
   EDITION = {Second},
 PUBLISHER = {Benjamin/Cummings Publishing Co., Inc., Reading, MA},
      YEAR = {1980},
     PAGES = {xv+313},
      ISBN = {0-8053-7026-9},
   MRCLASS = {13-02},
  MRNUMBER = {575344},
MRREVIEWER = {R.\ M.\ Fossum},
}

@article {EGAIV_IV,
    AUTHOR = {Grothendieck, A.},
     TITLE = {\'El\'ements de g\'eom\'etrie alg\'ebrique. {IV}. \'Etude
              locale des sch\'emas et des morphismes de sch\'emas {IV}},
   JOURNAL = {Inst. Hautes \'Etudes Sci. Publ. Math.},
  FJOURNAL = {Institut des Hautes \'Etudes Scientifiques. Publications
              Math\'ematiques},
    NUMBER = {32},
      YEAR = {1967},
     PAGES = {361},
      ISSN = {0073-8301,1618-1913},
   MRCLASS = {14.55},
  MRNUMBER = {238860},
MRREVIEWER = {J.\ P.\ Murre},
       URL = {http://www.numdam.org/item?id=PMIHES_1967__32__361_0},
}

@article {Toe11,
    AUTHOR = {To{\"e}n, Bertrand},
     TITLE = {Descente fid\`element plate pour les {$n$}-champs d'{A}rtin},
   JOURNAL = {Compos. Math.},
  FJOURNAL = {Compositio Mathematica},
    VOLUME = {147},
      YEAR = {2011},
    NUMBER = {5},
     PAGES = {1382--1412},
      ISSN = {0010-437X,1570-5846},
   MRCLASS = {14A20 (14F20 14F43)},
  MRNUMBER = {2834725},
MRREVIEWER = {Sylvain\ Brochard},
       DOI = {10.1112/S0010437X10005245},
       URL = {https://doi.org/10.1112/S0010437X10005245},
}

@article {Bri17,
    AUTHOR = {Brion, Michel},
     TITLE = {Commutative algebraic groups up to isogeny},
   JOURNAL = {Doc. Math.},
  FJOURNAL = {Documenta Mathematica},
    VOLUME = {22},
      YEAR = {2017},
     PAGES = {679--725},
      ISSN = {1431-0635,1431-0643},
   MRCLASS = {14L15 (14K02 18E35 18G05 18G20)},
  MRNUMBER = {3650225},
MRREVIEWER = {Thomas\ Kr\"amer},
       DOI = {10.25537/dm.2017v22.679-725},
       URL = {https://doi.org/10.25537/dm.2017v22.679-725},
}

@article {LT58,
    AUTHOR = {Lang, Serge and Tate, John},
     TITLE = {Principal homogeneous spaces over abelian varieties},
   JOURNAL = {Amer. J. Math.},
  FJOURNAL = {American Journal of Mathematics},
    VOLUME = {80},
      YEAR = {1958},
     PAGES = {659--684},
      ISSN = {0002-9327,1080-6377},
   MRCLASS = {14.00},
  MRNUMBER = {106226},
MRREVIEWER = {T.\ Matsusaka},
       DOI = {10.2307/2372778},
       URL = {https://doi.org/10.2307/2372778},
}

@book {CGP15,
    AUTHOR = {Conrad, Brian and Gabber, Ofer and Prasad, Gopal},
     TITLE = {Pseudo-reductive groups},
    SERIES = {New Mathematical Monographs},
    VOLUME = {26},
   EDITION = {Second},
 PUBLISHER = {Cambridge University Press, Cambridge},
      YEAR = {2015},
     PAGES = {xxiv+665},
      ISBN = {978-1-107-08723-1},
   MRCLASS = {20G15 (14L15)},
  MRNUMBER = {3362817},
       DOI = {10.1017/CBO9781316092439},
       URL = {https://doi.org/10.1017/CBO9781316092439},
}

@article {Con12a,
    AUTHOR = {Conrad, Brian},
     TITLE = {Finiteness theorems for algebraic groups over function fields},
   JOURNAL = {Compos. Math.},
  FJOURNAL = {Compositio Mathematica},
    VOLUME = {148},
      YEAR = {2012},
    NUMBER = {2},
     PAGES = {555--639},
      ISSN = {0010-437X,1570-5846},
   MRCLASS = {20G30 (20G35)},
  MRNUMBER = {2904198},
MRREVIEWER = {Alla\ S.\ Detinko},
       DOI = {10.1112/S0010437X11005665},
       URL = {https://doi.org/10.1112/S0010437X11005665},
}

@misc{BCS25,
      title={Generically trivial torsors under constant groups}, 
      author={Alexis Bouthier and Kestutis Cesnavicius and Federico Scavia},
      year={2025},
      eprint={2505.00505},
      archivePrefix={arXiv},
      primaryClass={math.AG},
      note={arXiv:2505.00505},
      url={https://arxiv.org/abs/2505.00505}, 
}

@article {Oes84,
    AUTHOR = {Oesterl{\'e}, Joseph},
     TITLE = {Nombres de {T}amagawa et groupes unipotents en
              caract\'eristique {$p$}},
   JOURNAL = {Invent. Math.},
  FJOURNAL = {Inventiones Mathematicae},
    VOLUME = {78},
      YEAR = {1984},
    NUMBER = {1},
     PAGES = {13--88},
      ISSN = {0020-9910,1432-1297},
   MRCLASS = {11E72 (20G35)},
  MRNUMBER = {762353},
MRREVIEWER = {T.\ Ono},
       DOI = {10.1007/BF01388714},
       URL = {https://doi.org/10.1007/BF01388714},
}

@article {dJ98,
    AUTHOR = {de Jong, A. J.},
     TITLE = {Homomorphisms of {B}arsotti-{T}ate groups and crystals in
              positive characteristic},
   JOURNAL = {Invent. Math.},
  FJOURNAL = {Inventiones Mathematicae},
    VOLUME = {134},
      YEAR = {1998},
    NUMBER = {2},
     PAGES = {301--333},
      ISSN = {0020-9910,1432-1297},
   MRCLASS = {14L05 (13A35 14F30)},
  MRNUMBER = {1650324},
MRREVIEWER = {R.\ T.\ Hoobler},
       DOI = {10.1007/s002220050266},
       URL = {https://doi.org/10.1007/s002220050266},
}

@book {FGA,
    AUTHOR = {Fantechi, Barbara and G\"ottsche, Lothar and Illusie, Luc and
              Kleiman, Steven L. and Nitsure, Nitin and Vistoli, Angelo},
     TITLE = {Fundamental algebraic geometry},
    SERIES = {Mathematical Surveys and Monographs},
    VOLUME = {123},
      NOTE = {Grothendieck's FGA explained},
 PUBLISHER = {American Mathematical Society, Providence, RI},
      YEAR = {2005},
     PAGES = {x+339},
      ISBN = {0-8218-3541-6},
   MRCLASS = {14-06 (14A15 14D15 14F20)},
  MRNUMBER = {2222646},
MRREVIEWER = {Liam\ O'Carroll},
       DOI = {10.1090/surv/123},
       URL = {https://doi.org/10.1090/surv/123},
}

@article{Ros25,
    author = {Rosengarten, Zev},
    title = {Permawound unipotent groups},
    journal = {Transform. Groups},
    year = {2025},
    volume = {30},
    number = {4},
    pages = {1979--2031},
    doi = {10.1007/s00031-024-09846-3},
}

@article{Ros21,
    author = {Rosengarten, Zev},
    title = {Translation-invariant line bundles on linear algebraic groups},
    journal = {J. Algebraic Geom.},
    year = {2021},
    volume = {30},
    number = {3},
    pages = {433--455},
    doi = {10.1090/jag/753},
    url = {https://doi.org/10.1090/jag/753},
}

@article {MB12,
    AUTHOR = {Moret-Bailly, Laurent},
     TITLE = {An extension of {G}reenberg's theorem to general valuation
              rings},
   JOURNAL = {Manuscripta Math.},
  FJOURNAL = {Manuscripta Mathematica},
    VOLUME = {139},
      YEAR = {2012},
    NUMBER = {1-2},
     PAGES = {153--166},
      ISSN = {0025-2611,1432-1785},
   MRCLASS = {13B40 (13F30 14G27)},
  MRNUMBER = {2959675},
MRREVIEWER = {Jean-Luc\ Chabert},
       DOI = {10.1007/s00229-011-0510-5},
       URL = {https://doi.org/10.1007/s00229-011-0510-5},
}

@article {Ray70,
    AUTHOR = {Raynaud, M.},
     TITLE = {Sp\'ecialisation du foncteur de {P}icard},
   JOURNAL = {Inst. Hautes \'Etudes Sci. Publ. Math.},
  FJOURNAL = {Institut des Hautes \'Etudes Scientifiques. Publications
              Math\'ematiques},
    NUMBER = {38},
      YEAR = {1970},
     PAGES = {27--76},
      ISSN = {0073-8301,1618-1913},
   MRCLASS = {14.55},
  MRNUMBER = {282993},
MRREVIEWER = {R.\ T.\ Hoobler},
       URL = {http://www.numdam.org/item?id=PMIHES_1970__38__27_0},
}

@article {MB85,
    AUTHOR = {Moret-Bailly, Laurent},
     TITLE = {Pinceaux de vari\'et\'es ab\'eliennes},
   JOURNAL = {Ast\'erisque},
  FJOURNAL = {Ast\'erisque},
    NUMBER = {129},
      YEAR = {1985},
     PAGES = {266},
      ISSN = {0303-1179,2492-5926},
   MRCLASS = {14K05 (11G10 14K10)},
  MRNUMBER = {797982},
MRREVIEWER = {Ching-li\ Chai},
}

@article {Zar76,
    AUTHOR = {Zarhin, Ju.\ G.},
     TITLE = {Abelian varieties in characteristic {$p$}},
   JOURNAL = {Mat. Zametki},
  FJOURNAL = {Akademiya Nauk SSSR. Matematicheskie Zametki},
    VOLUME = {19},
      YEAR = {1976},
    NUMBER = {3},
     PAGES = {393--400},
      ISSN = {0025-567X},
   MRCLASS = {14K15 (14G15)},
  MRNUMBER = {422287},
MRREVIEWER = {Michiel\ Hazewinkel},
}

@book {Gro62,
    AUTHOR = {Grothendieck, Alexander},
     TITLE = {Fondements de la g\'eom\'etrie alg\'ebrique. [{E}xtraits du
              {S}\'eminaire {B}ourbaki, 1957--1962.]},
 PUBLISHER = {Secr\'etariat math\'ematique, Paris},
      YEAR = {1962},
     PAGES = {ii+205},
   MRCLASS = {14.00},
  MRNUMBER = {146040},
}

@book {Ser06,
    AUTHOR = {Sernesi, Edoardo},
     TITLE = {Deformations of algebraic schemes},
    SERIES = {Grundlehren der mathematischen Wissenschaften [Fundamental
              Principles of Mathematical Sciences]},
    VOLUME = {334},
 PUBLISHER = {Springer-Verlag, Berlin},
      YEAR = {2006},
     PAGES = {xii+339},
      ISBN = {978-3-540-30608-5; 3-540-30608-0},
   MRCLASS = {14D15 (14B05 14B10 14B12 14B20 14B25 14D20)},
  MRNUMBER = {2247603},
MRREVIEWER = {Marko\ Roczen},
}

@article {Zar14,
    AUTHOR = {Zarhin, Yuri G.},
     TITLE = {Abelian varieties over fields of finite characteristic},
   JOURNAL = {Cent. Eur. J. Math.},
  FJOURNAL = {Central European Journal of Mathematics},
    VOLUME = {12},
      YEAR = {2014},
    NUMBER = {5},
     PAGES = {659--674},
      ISSN = {1895-1074,1644-3616},
   MRCLASS = {11G10 (14K15)},
  MRNUMBER = {3165576},
MRREVIEWER = {Ivica\ Gusi\'c},
       DOI = {10.2478/s11533-013-0370-1},
       URL = {https://doi.org/10.2478/s11533-013-0370-1},
}

@article {Kah06,
    AUTHOR = {Kahn, Bruno},
     TITLE = {Sur le groupe des classes d'un sch\'ema arithm\'etique},
      NOTE = {With an appendix by Marc Hindry},
   JOURNAL = {Bull. Soc. Math. France},
  FJOURNAL = {Bulletin de la Soci\'et\'e{} Math\'ematique de France},
    VOLUME = {134},
      YEAR = {2006},
    NUMBER = {3},
     PAGES = {395--415},
      ISSN = {0037-9484,2102-622X},
   MRCLASS = {14G40 (14C22)},
  MRNUMBER = {2245999},
MRREVIEWER = {Cristian\ D.\ Gonz\'alez-Avil\'es},
       DOI = {10.24033/bsmf.2515},
       URL = {https://doi.org/10.24033/bsmf.2515},
}
